\documentclass[pdflatex,sn-mathphys-num]{sn-jnl}
\usepackage{amsmath}
\usepackage{amssymb}
\usepackage{esint}
\usepackage{needspace}
\usepackage{etoolbox}
\usepackage{accsupp}

\ifdefined\pdfglyphtounicode
  \pdfglyphtounicode{parenleftbig}{0028}
  \pdfglyphtounicode{parenrightbig}{0029}
  \pdfglyphtounicode{parenleftBig}{0028}
  \pdfglyphtounicode{parenrightBig}{0029}
  \pdfglyphtounicode{parenleftbigg}{0028}
  \pdfglyphtounicode{parenrightbigg}{0029}
  \pdfglyphtounicode{bracketleftbig}{005B}
  \pdfglyphtounicode{bracketrightbig}{005D}
  \pdfglyphtounicode{bracketleftBig}{005B}
  \pdfglyphtounicode{bracketrightBig}{005D}
  \pdfglyphtounicode{bracketleftbigg}{005B}
  \pdfglyphtounicode{bracketrightbigg}{005D}
  \pdfglyphtounicode{braceleftbig}{007B}
  \pdfglyphtounicode{bracerightbig}{007D}
  \pdfglyphtounicode{braceleftBig}{007B}
  \pdfglyphtounicode{bracerightBig}{007D}
  \pdfglyphtounicode{braceleftbigg}{007B}
  \pdfglyphtounicode{bracerightbigg}{007D}
  \pdfglyphtounicode{braceleftBigg}{007B}
  \pdfglyphtounicode{bracerightBigg}{007D}
  \pdfglyphtounicode{vextendsingle}{23D0}
  \pdfglyphtounicode{radicalbig}{221A}
  \pdfglyphtounicode{hatwide}{02C6}
  \pdfglyphtounicode{tfm:esint10/acute}{222B}
  \pdfglyphtounicode{tfm:esint10/circumflex}{222B}
  \pdfglyphtounicode{tfm:esint10/ffl}{2A0F}
  \pdfglyphtounicode{tfm:esint10/space}{2A0F}
\fi

\let\printedmapsto\mapsto
\let\printedimplication\Longrightarrow
\renewcommand{\mapsto}{\mathrel{\BeginAccSupp{method=hex,unicode,ActualText=21A6}%
  \printedmapsto\EndAccSupp{}}}
\renewcommand{\Longrightarrow}{\mathrel{\BeginAccSupp{method=hex,unicode,ActualText=27F9}%
  \printedimplication\EndAccSupp{}}}

\theoremstyle{thmstyleone}
\newtheorem{theorem}{Theorem}[section]
\newtheorem{proposition}[theorem]{Proposition}
\newtheorem{lemma}[theorem]{Lemma}
\newtheorem{corollary}[theorem]{Corollary}

\DeclareMathOperator{\Ric}{Ric}
\DeclareMathOperator{\Div}{div}
\DeclareMathOperator{\tr}{tr}
\DeclareMathOperator{\Vol}{Vol}
\DeclareMathOperator{\diam}{diam}
\newcommand{\rough}{\operatorname{tr}_g\nabla^2}
\newcommand{\lie}{\mathcal L}
\newcommand{\eps}{\varepsilon}
\DeclareMathOperator{\rank}{rank}
\newcommand{\Size}{\mathcal N}
\newcommand{\low}{\Pi_{\Lambda_0}}
\newcommand{\defK}{\kappa_K}
\AtBeginDocument{\interdisplaylinepenalty=10000}

\begin{document}
\hypersetup{
 pdftitle={Vorticity observations and quantitative rigidity for quasi-Einstein structures with a negative parameter},
 pdfauthor={Zhishu Wang},
 pdfsubject={Quantitative rigidity for approximate quasi-Einstein structures},
 pdfkeywords={quasi-Einstein equation, quantitative rigidity, vorticity, stationary density, pinching}
}
\title[Vorticity observations and quantitative rigidity for quasi-Einstein structures with a negative parameter]
{\textbf{Vorticity observations and quantitative rigidity for quasi-Einstein structures with a negative parameter}}

\makeatletter
\patchcmd{\email}{;\ }{}{}
  {\PackageError{manuscript}{Email punctuation patch failed}{Check the class version.}}
\makeatother
\author*[1]{\fnm{Zhishu} \sur{Wang}}\email{2531051071@st.btbu.edu.cn}
\affil*[1]{\orgdiv{School of Mathematics and Statistics}, \orgname{Beijing Technology and Business University}, \orgaddress{\city{Beijing} \postcode{100048}, \country{China}}}

\abstract{We study quantitative rigidity for the quasi-Einstein equation with $m<0$ and $\lambda=-1$. On closed connected manifolds with $\Ric_g\ge-Kg$ and $\diam_g M\le D$, the residual $\|E_m(X)\|_2$ and the low Hodge modes $\Pi_{\Lambda_0}dX^\flat$ control $\|X\|_{H^1}+\|\Ric_g+g\|_2$, with $\Lambda_0$ independent of volume. In dimension three, the residual alone suffices for $m\le-1+e^{-9-6D\sqrt K}$. The extension past $m=-1$ follows by estimating the stationary density of $\Delta-Y$ along the heat flow, where $Y=\theta(|X|^2)X$ is the truncation used in the adjoint test. When $\lambda<0$ varies with $\int_M X(\lambda)\,dV_g\le0$, a logarithmic multiplier raises the coefficient of $-\max_M\lambda$ in the lower bound on $\left(\frac{\|X\|_{10}^{10}}{\|X\|_4^4}\right)^{1/3}$ for nontrivial solutions with $m\ne-2$.}


\makeatletter
\ifnum\aucount=1\relax
  \patchcmd{\@maketitle}{Corresponding author(s). E-mail(s):}
    {Corresponding author. E-mail:}{}
    {\PackageError{manuscript}{Title wording patch failed}{Check the class version.}}
\fi
\makeatother
\maketitle

\section{Introduction}

On a closed connected Riemannian manifold $(M^n,g)$ with $n\ge2$, a smooth vector field $X$ satisfies the quasi-Einstein equation if
\begin{equation}\label{qee}
 \Ric_g+\frac12\lie_Xg-\frac1m X^\flat\otimes X^\flat=\lambda g ,
\end{equation}
where $m\ne0$, $X^\flat=g(X,\cdot)$ and $A_X=\frac12\lie_Xg$. We take $\lambda$ constant unless otherwise specified. A solution $X=0$ is called trivial, and at this moment, the equation reduces to $\Ric_g=\lambda g$.

When $\lambda<0$, replacing $(g,X)$ by $\big(|\lambda|g,|\lambda|^{-1}X\big)$ reduces the problem to $\lambda=-1$. Since $\nabla X^\flat=A_X+\frac12dX^\flat$, only the symmetric part of $\nabla X^\flat$ occurs in \eqref{qee}. For an arbitrary smooth pair $(g,X)$, we measure the error in \eqref{qee} and the skew part of the derivative by the residual and the vorticity
\begin{equation}\label{res}
 E_m(X)=\Ric_g+A_X-\frac1m X^\flat\otimes X^\flat+g,
 \qquad \Omega_X=dX^\flat .
\end{equation}

On a closed manifold, Colling and Dunajski proved that every exact solution with $\lambda\le0$ and $m\le2-n$ is trivial \cite[Theorem~1.3 and the discussion following its proof]{CD}, they conjectured that $X=0$ holds for all $m<0$ and $\lambda\le0$. This conjecture has been addressed in part by de Carvalho and Costa-Filho for $m\le-2$ in every dimension $n\ge2$ \cite[Theorem~F]{CC}, so this leaves the intervals $(-1,0)$ in dimension three and $(-2,0)$ in dimensions $n\ge4$.

At $\lambda=-1$, a quantitative form of the conjecture reads
\[\|X\|_{H^1}+\|\Ric_g+g\|_2\le C\|E_m(X)\|_2 .\]
Under $\Ric_g\ge-Kg$ and $\diam_g M\le D$, we prove this estimate for $m$ in intervals entering $(-1,0)$ in dimension three and $(-2,0)$ for $n\ge4$. To cover all $m<0$, we add a term involving finitely many coefficients of $dX^\flat$ to the right-hand side, it vanishes for every closed one-form $X^\flat$, even when there is no global potential.

When $X^\flat=df$ for a potential $f$, the function $f$ determines the measure $e^{-f}dV_g$ in the weighted formulation of \eqref{qee} \cite{CaseSM}. For $m>0$, Wang used heat kernel comparison for this measure to bound the first nonzero eigenvalue of $-\Delta+\langle\nabla f,\nabla\cdot\rangle$ \cite[Theorems~2.1 and~3.2]{Wang}, and the same potential has a geometric interpretation for integers $m\ge2$. With a suitable $m$-dimensional Einstein fiber $(F,g_F)$, the warped product $g+e^{-2f/m}g_F$ is Einstein \cite[Theorem~2.2]{CSW}, \cite[Proposition~1.1]{HPW}. In this setting, if the base is closed and $\lambda\le0$, the warping function $e^{-f/m}$ must be constant \cite[Theorem~1]{KK}. Conversely, the compact examples of L\"u, Page and Pope have $\lambda>0$ and nonconstant $f$ \cite{LPP}. Even for $m<0$, the conclusion $df=0$ remains valid when $\lambda\le0$, by a direct argument on the base \cite[Proposition~2.4]{CD}, \cite[Lemma~35]{CC}.

A closed one-form has a local potential, but its periods need not vanish. At $m=2$, where \eqref{qee} is the vacuum near-horizon equation \cite[Eq.~(66)]{KL}, the static product of Lim with $\lambda<0$ has $\Omega_X=0$, while $\int_\gamma X^\flat\ne0$ along the circle factor $\gamma$ \cite{Lim}, \cite[Eq.~(1.4)]{BGKWs}. More generally, for $m>0$ and $\lambda<0$, $X$ is parallel on every compact static solution \cite[Theorem~1.1]{Wylie}. For a general smooth $X$, the obstruction even to a local potential is $\Omega_X$ itself. In the prolongation of Nurowski and Randall \cite[Eqs.~(2), (7)]{NR}, the relevant two-form is $\frac12\Omega_X$ for $c_1=-\frac1m$ and $c_2=-1$.

We use the probability measure $d\mu=\frac{dV_g}{\Vol_g M}$ throughout. Unless another measure is indicated, $\int$ means $\int_M\,d\mu$ and $\|T\|_p=(\int |T|^p)^{1/p}$ for $0<p<\infty$, with $\|T\|_\infty=\operatorname*{ess\,sup}_M|T|$. For $0<p<1$, this is a quasi-norm. In addition to $\|X\|_{H^1}$ and $\|\Ric_g+g\|_2$, we estimate the quadratic term in \eqref{res} and the vorticity. Write
\begin{equation}\label{size}
 \Size(X)=\|X\|_{H^1}+\|X\|_4^2+\|\Ric_g+g\|_2+\|\Omega_X\|_2 ,
 \qquad \|X\|_{H^1}^2=\|X\|_2^2+\|\nabla X\|_2^2 ,
\end{equation}
here $\|X\|_4^2=\|X^\flat\otimes X^\flat\|_2$, and let $H_j=d\delta+\delta d$ be the Hodge Laplacian on $j$-forms.

\Needspace{9\baselineskip}
In the $L^2(d\mu)$ closure of the exact two-forms, we choose an orthonormal basis $(e_j)$ with $H_2e_j=\lambda_j e_j$, $0<\lambda_1\le\lambda_2\le\cdots$, counting multiplicities. For a two-form $\omega$, the orthogonal projection onto the span of the $e_j$ with $\lambda_j\le\Lambda$ is
\begin{equation}\label{projection}
 \Pi_\Lambda\omega =\sum_{0<\lambda_j\le\Lambda}  \left(\int_M\langle\omega,e_j\rangle\,d\mu\right)e_j .
\end{equation}
For $\omega=dX^\flat$, the squared norm of this projection is
\[\|\Pi_\Lambda\Omega_X\|_2^2 =\sum_{0<\lambda_j\le\Lambda}
    \left|\int\langle dX^\flat,e_j\rangle\right|^2 .\]
The sum includes the whole eigenspace at $\Lambda$, so it is independent of the basis and vanishes for $\Lambda<\lambda_1$.

Fix a compact interval $I\subset(-\infty,0)$, $K\ge0$ and $D>0$. In the first two theorems, we assume
\begin{equation}\label{geometry}
 \Ric_g\ge-Kg,\qquad \diam_g M\le D .
\end{equation}

\begin{theorem}\label{obs}
Under \eqref{geometry} there are $\Lambda_0\ge1$ and $C$ depending only on $n,I,K,D$ such that, for $m\in I$,
\begin{equation}\label{main}
 \Size(X)\le C\left(\|E_m(X)\|_2+
 \left|1+\frac2m\right|\|\low\Omega_X\|_2\right).
\end{equation}
Moreover, $\rank\Pi_\Lambda\le C(1+\Lambda)^{n/2}$ for $\Lambda\ge1$. For each $p>0$, one may replace $\|\low\Omega_X\|_2$ in \eqref{main} by $\|\Omega_X\|_p$ with a constant $C_p$ depending also on $p$.

There is an $\eps_p>0$ depending only on $n,I,K,D,p$ such that
\begin{equation}\label{small}
 \min\{\|\low\Omega_X\|_2,\|\Omega_X\|_p\}\le\eps_p
 \quad\Longrightarrow\quad \Size(X)\le C\|E_m(X)\|_2 ,
\end{equation}
where the constant $C$ is independent of $p$.
\end{theorem}

The number of coefficients in \eqref{main} is bounded independently of $\Vol_g M$. If their $\ell^2$ norm is small, \eqref{small} gives $\Size(X)\le C\|E_m(X)\|_2$ with no restriction on the residual. A sufficient condition that involves no derivatives of $X$ follows from the estimate in the proof of Corollary~\ref{smoothed},
\[ \|\low\Omega_X\|_2\le C\inf_{d\xi=0}\|X^\flat-\xi\|_1 .\]

At a maximum of $u=|X|^2$, the term $A_X(X,X)=\frac12 X(u)=0$, so evaluating \eqref{res} at that point gives $\|X\|_\infty^2\le|m|\max\{K-1,0\}$ for an exact solution. An $L^2$ bound on the residual instead controls the integral of $u^2+|\nabla X|^2$ over $\{u>L\}$. For $|m|(K-1)_+<L_0<L$, the weight $w$ in the proof of Lemma~\ref{tail} vanishes on $[0,L_0]$ and satisfies $w(u)\ge w(L)>0$ on $\{u>L\}$. With $\Phi(v)=\int_0^v w(t)\,dt$, integration by parts gives $\int w(u)X(u)=-\int\Phi(u)\Div X$, and the trace of \eqref{res} bounds $\Div X$ from above. We can then estimate $\int w(u)u^2$, and testing \eqref{roughresi} with $w(u)X$ also controls $\int w(u)|\nabla X|^2$. The truncation $Y=\theta(u)X$ in Corollary~\ref{cut} thus satisfies
\[ \|Y\|_\infty\le C,\qquad \|X-Y\|_{H^1}+\|E_m(Y)\|_2\le C\|E_m(X)\|_2 .\]

For the bounded field $Y$, take $V=AY+\nabla\chi$ in \eqref{firstorder} with $A$ constant. Here $dV^\flat=A\,dY^\flat$, while the coefficient of $|m|F$ becomes
\[ A\left(\frac2{|m|}|Y|^2-\Div Y\right)-\Delta\chi+\frac2{|m|}Y(\chi).\]
The mean of this coefficient with respect to the stationary density of the drift $\frac2{|m|}Y$ is independent of $\chi$. In Proposition~\ref{adjtest}, we choose $\chi$ so that \eqref{master} contains positive multiples of both $\|Y\|_2^2$ and $A\|dY^\flat\|_2^2$. The bound $\|Y\|_\infty\le C$ makes the constant in the estimate $\|\chi\|_{H^2}\le C\|Y\|_{H^1}$ uniform.

In \eqref{coerc}, the vorticity term is still the full $\|\Omega_Y\|_{p_*}$. For $\lambda_j>\Lambda\ge1$, the coexact primitive $\lambda_j^{-1}\delta e_j$ of $e_j$ has $L^2$ norm at most $\Lambda^{-1/2}$. Because this primitive is divergence-free, its derivative appears on the right side of \eqref{firstorder} only in the residual pairing. The Bochner formula bounds this derivative in $L^2$ uniformly, even for the primitive of $L^2$-normalized finite sums of high modes. In Proposition~\ref{split}, the factor $\Lambda^{-1/2}$ in \eqref{high} multiplies $\|\Omega_X\|_2$, so we can absorb the resulting term for large $\Lambda$.

\Needspace{12\baselineskip}
\begin{theorem}\label{free}
Assume \eqref{geometry} and $m\in I$. There is a constant $C=C(n,I,K,D)$ such that
\begin{equation}\label{unobs}
 m\le-\min\{n-2,2\}+\eta
 \quad\Longrightarrow\quad \Size(X)\le C\|E_m(X)\|_2 ,
\end{equation}
where we may take
\begin{equation}\label{widthformula}
 \eta=
 \begin{cases}
 0,& n=2,\\[2pt]
 \exp(-9-6D\sqrt K),& n=3,\\[2pt]
 \min\left\{1,\dfrac{2}{\sqrt{1+K}}\right\},& n\ge4 .
 \end{cases}
\end{equation}
\end{theorem}

In dimension three, we may interpret \eqref{unobs} as a lower bound on the diameter near $m=-1$. If $E_m(X)=0$, $X\not\equiv0$ and $-1<m\le-\frac12$, taking $D=\diam_g M$ gives
\[1+m>e^{-9-6\sqrt K\,\diam_g M}.\]
For a sequence of such solutions with $K>0$ fixed and $m_j\to-1$ from above, the diameters grow at least as fast as $\log\frac1{1+m_j}$ by \eqref{rate}.

The diameter enters through the oscillation of the positive stationary density $\Psi$ of the operator $\Delta-X$, normalized by
\begin{equation}\label{psi}
 \Div(\nabla\Psi+\Psi X)=0,\qquad \int\Psi=1 .
\end{equation}
The constant $\Psi=1$ solves \eqref{psi} exactly when $\Div X=0$. For solutions of \eqref{qee} with constant $\lambda$ and $m\ne0$, Costa-Filho gave a unified proof of the equivalences \cite[Theorem~1.1(a)--(b)]{CF}
\[\Div X=0 \quad\Longleftrightarrow\quad \lie_Xg=0 \quad\Longleftrightarrow\quad dR_g=0 ,\]
where $R_g$ denotes the scalar curvature. For a divergence-free solution, $X$ is Killing by a result of Cochran \cite[Corollary~1.4]{Cochran}, the same conclusion was also obtained by Bahuaud et al.\ for $n\ge3$ and $m\ne-2$ \cite[Theorem~1.1]{BGKWi}. Under $m<0$ and $\lambda\le0$, one even has $X=0$ \cite[Proposition~2.4]{BGKWi}, \cite[Proposition~2.2]{CF}.

In dimension three, Cochran proved local homogeneity under the assumption $dR_g=0$ \cite{Cochran3}. For $m<0$ and $\lambda<0$, Lim's classification rules out nontrivial solutions in this case \cite[Theorem~1.7(6)]{Lim}. In any dimension, Ghosh proved that $dR_g=0$ implies $\lie_Xg=0$ \cite[Theorem~4.2]{Ghosh}, and the converse follows by setting the conformal factor to zero in \cite[Eqs.~(5.18)--(5.19)]{Ghosh}. To deduce the Killing equation, Sharma required only the integral bound $\int X(R_g)\le0$ \cite[Theorem~1.1]{Sharma}. De Carvalho and Costa-Filho relate this integral to $\Div X$ in \cite[Section~4, Corollary~23 and the subsequent discussion]{CC}.

For a general field $X$, we measure the deviation from $\Psi\equiv1$ by
\begin{equation}\label{osc}
 B_\Psi=\frac{\max_M\Psi}{\min_M\Psi},\qquad
 \mathcal A_m(\Psi)=(2-m)(n-2+m)_+\big(B_\Psi^{-2/m}-1\big),
\end{equation}
where $t_+=\max\{t,0\}$. We also allow $\Ric_g$ to fall below $-Kg$, measuring the error by
\[\defK=\big(-K-\lambda_{\min}(\Ric_g)\big)_+ .\]
Thus $\Ric_g\ge-(K+\defK)g$, with $\defK$ minimal pointwise. In integral Ricci comparison, the same deficit appears for the model of sectional curvature $-\frac K{n-1}$ \cite{PW}.

\begin{theorem}\label{oscThm}
Let $m<0$. If $E_m(X)=0$ and
\begin{equation}\label{oscexact}
 \mathcal A_m(\Psi)\le 2n+\frac{nm^2}{|m|+\|X\|_\infty^2},
\end{equation}
then $X=0$. For arbitrary smooth pairs, fix $m\in I$, $B\ge1$, $K\ge0$ and $0<\delta_0\le1$. Suppose
\begin{equation}\label{oscquant}
 B_\Psi\le B,\qquad \mathcal A_m(\Psi)\le 2n+(1-\delta_0)\frac{n|m|}{\max\{K,1\}},
\end{equation}
then one has
\begin{equation}\label{oscbound}
 \Size(X)\le C(n,I,B,K,\delta_0)\big(\|E_m(X)\|_2+\|\defK\|_2\big).
\end{equation}
\end{theorem}

The ratio $B_\Psi$ in \eqref{oscbound} arises in the comparison of the two weights. For $E_m(X)=0$, put
\[W=\Psi^{2/m}(X+\nabla\log\Psi),\qquad q=W(\log\Psi).\]
After splitting off the trace, the identity of Colling and Dunajski \cite[Eq.~(2.7)]{CD} reads
\[\int\Psi^{1-2/m}Q=0,\qquad Q=|A_W^0|^2-\frac{(2-m)(n-2+m)}{nm^2}q^2 ,\]
where $A_W^0$ is the trace-free part of $A_W$. For $m>2-n$, the coefficient of $q^2$ is negative. Polarizing Yano's formula between $W$ and $\Psi W$ gives a lower bound for $\int\Psi Q$ (Proposition~\ref{two}). Comparing the two weights as in \eqref{weightcomp} supplies the upper bound,
\[\frac{2}{m^2}\int\Psi q^2 \le \int\Psi Q \le \frac{\mathcal A_m(\Psi)}{nm^2}\int\Psi q^2 .\]
If $\mathcal A_m(\Psi)\le2n$, the quartic term in \eqref{d2} forces $W=0$ even at $\lambda=0$ (Corollary~\ref{steady}). At $\lambda=-1$, the additional term $|W|^2$ yields the larger threshold in \eqref{oscexact}.

In dimension three, the exponent in \eqref{widthformula} comes from bounding $\log B_\Psi$ by the heat flow. For $P_t=e^{t\Delta}$, \eqref{psi} yields $\partial_tP_t\Psi=-P_t\Div(\Psi X)$. After integration by parts, a differential Harnack inequality for the heat kernel controls $\partial_t\log P_t\Psi$, and applied to $P_t\Psi$, it also controls $|\nabla\log P_t\Psi|$. Integration along a minimizing geodesic then introduces the diameter (Proposition~\ref{ratio}).

The vorticity term in \eqref{main} carries the factor $|s|$, where $s=1+\frac2m$, and therefore vanishes at $m=-2$. For $m<-2$, so that $s>0$, let $\varphi$ be a positive eigenfunction, with eigenvalue $\mu_1$, of the adjoint of the operator in \cite[Eq.~(44)]{CC}. Testing \eqref{firstorder} with $V^\flat=d\varphi+s\varphi Y^\flat$ gives \eqref{signid}. Both terms on the left are nonnegative, so the estimate for $s\int\varphi|\Omega_Y|^2$ remains uniform as $\mu_1\to0$.

In the remaining range $-2<m<0$, we have $s<0$, but the coefficient $\frac14s^2$ of $\|X\|_4^4$ in \eqref{square} is still positive. With $\lambda$ variable, $E_{m,\lambda}=E_m(X)-(1+\lambda)g$, and the extra integral is $\int X(\lambda)=-\int\lambda\Div X$. For $n\ge2$, $m<0$ and $m\ne-2$, de Carvalho and Costa-Filho \cite[Corollary~27]{CC} proved rigidity when $\lambda<0$, $\int X(\lambda)\le0$ and
\[\|X\|_\infty^2\le(-\max_M\lambda)\frac{8m^2}{(m+2)^2}.\]
Their bound uses $\int|X|^4\le\|X\|_\infty^2\int|X|^2$. Writing
\begin{equation}\label{moment}
 \mathcal M(X)=\left(\frac{\int |X|^{10}}{\int |X|^4}\right)^{1/3} \quad (X\not\equiv0),\qquad \mathcal M(0)=0,
\end{equation}
we obtain, for nontrivial solutions with $m<0$, $m\ne-2$, $\lambda<0$ and $\int X(\lambda)\le0$, \[(-\max_M\lambda)\frac{8m^2}{(m+2)^2}<\frac{\int |X|^4}{\int |X|^2}\le\mathcal M(X).\] In \cite[Theorem~24, Eq.~(22)]{CC}, $\Div X-\frac{m-2}{2m}|X|^2$ has negative mean, so the first inequality is strict. The second follows by H\"older's inequality as in \eqref{momentineq}. Applying a logarithmic multiplier to $\int|X|^2\Div X$ in \eqref{energyid} raises the coefficient of $-\max_M\lambda$ to
\begin{equation}\label{threshold}
 L(m)=\frac{8m^2}{(m+2)^2}
 \left(1+\frac{3(2-m)^2}{4(4-m)^2}\right)\quad(m\ne-2), \qquad L(-2)=+\infty .
\end{equation}
\Needspace{6\baselineskip}
\begin{theorem}\label{pinch}
Let $m<0$.
\begin{enumerate}
\item[\textup{(i)}] Suppose $E_{m,\lambda}=0$, $\lambda<0$ and $\int X(\lambda)\le0$. If
\begin{equation}\label{pbound}
 \mathcal M(X)\le(-\max_M\lambda)L(m),
\end{equation}
then $X=0$.
\item[\textup{(ii)}] For $\lambda=-1$ and $K\ge0$, assume
\begin{equation}\label{Kcond}
 |m|(K-1)_+\le L(m).
\end{equation}
Then for every smooth pair $(g,X)$,
\begin{equation}\label{Kbound}
 \Size(X)\le C(n,m,K)\big(\|E_m(X)\|_2+\|\defK\|_2\big).
\end{equation}
One can choose $C$ uniformly on compact subsets of the parameter region in \eqref{Kcond} with $m<0$.
\end{enumerate}
\end{theorem}

Since $\mathcal M(X)^3$ is the average of $|X|^6$ with weight $|X|^4$ for $X\not\equiv0$, we have $\mathcal M(X)<\|X\|_\infty^2$ unless $|X|$ is constant. For example, at $m=-\frac12$ and $\lambda=-1$, condition \eqref{pbound} replaces $\mathcal M(X)\le\frac89$ by the weaker requirement $\mathcal M(X)\le\frac{266}{243}$.

The two moments in \eqref{moment} enter the estimate of $\int |X|^2\Div X$. For $u=|X|^2$ and $L>0$, set $t=\log\frac Lu$ on $\{u>0\}$, so $t$ is the derivative of $u(1+\log\frac Lu)$. In the proof of Lemma~\ref{mul}, multiplying \eqref{logineq} of Lemma~\ref{loglemma} by $u^2$ gives the terms $u^2(e^t-1)=u(L-u)$ and $u^2(e^{-3t}-1)=L^{-3}u^5-u^2$. Choosing $L=\mathcal M(X)$ when $X\not\equiv0$ makes the integral of the second term zero.

At $m=-2$, de Carvalho and Costa-Filho proved rigidity for $\lambda\le0$ under the integral hypothesis \cite[Corollary~25]{CC}. Since $L(m)\to+\infty$ as $m\to-2$, for fixed $K$, the condition $|m|(K-1)_+\le L(m)$ holds on an interval to the right of $-2$. For $n\ge4$, we already have $|m|(K-1)_+<\frac{8m^2}{(m+2)^2}$ on $-2<m\le-2+\eta$ with $\eta$ as in \eqref{widthformula}. The larger coefficient $L(m)$ extends the range of $K$ in \eqref{Kbound}, and \eqref{strictL} permits equality in \eqref{Kcond}.

\section{Integral identities and truncation}\label{trunc}

We identify vectors and covectors via $g$ and abbreviate $X^\flat\otimes X^\flat$ to $X^{\otimes2}$. No orientation is needed when integrating against $d\mu$. Our signs are fixed by
\[ \Delta=\Div\nabla,\quad \delta X^\flat=-\Div X,\quad H_1 X^\flat=-\rough X^\flat+\Ric(X,\cdot).\]
For two-tensors $T,S$, donate $(\Div T)_j=\nabla^iT_{ij}$ and $T:S=T_{ij}S^{ij}$. For a two-form $\Omega$, we use $(\delta\Omega)_j=-\nabla^i\Omega_{ij}$, $(\iota_X\Omega)_j=X^i\Omega_{ij}$ and $|\Omega|^2=\frac12\Omega_{ij}\Omega^{ij}$, hence $|\nabla X|^2=|A_X|^2+\frac12|\Omega_X|^2$.

For $m<0$ and $\lambda\in C^\infty(M)$, write $E=E_{m,\lambda}$ and $\Omega=\Omega_X$. Following \cite[Eq.~(46)]{CC}, we use the scalar $F$, now allowing nonconstant $\lambda$. For $V\in C^\infty(TM)$, we set
\begin{align}
 F&=\lambda+\frac{\Div X-|X|^2}{|m|},\label{Fdef}\\
 \mathcal E_X(V)&=\int \big[2E(X,V)+E:(2A_V-(\Div V)g)\big] .\label{error}
\end{align}
After integration by parts, the derivatives in $-2\Div E+d\tr E$ fall on $V$, so
\[ \left|\int\langle 2E(X,\cdot)-2\Div E+d\tr E,V\rangle\right|=|\mathcal E_X(V)| \le C(n)\|E\|_2\big(\||X|\,|V|\|_2+\|\nabla V\|_2\big).\]

\begin{lemma}\label{bianchi}
For any smooth pair $(g,X)$ we have
\begin{equation}\label{roughresi}
 \rough X^\flat+\Ric(X,\cdot)+\frac{2}{|m|}\big((\Div X)X^\flat+\iota_X\Omega\big)=2\Div E-d\tr E-(n-2)d\lambda .
\end{equation}
For every smooth field $V$,
\begin{equation}\label{firstorder}
\begin{aligned}
 &\int\langle\Omega,dV^\flat\rangle+\left(1+\frac2m\right)\int\Omega(X,V)\\
 &\quad=\int F\big(2\langle X,V\rangle-|m|\Div V\big)
       +\mathcal E_X(V)+(n-2+m)\int V(\lambda).
\end{aligned}
\end{equation}
\end{lemma}

\begin{proof}
For $E=0$ and variable $\lambda$, we recover \eqref{roughresi} from \cite[Lemma~8, Eq.~(9)]{DLC} by the Weitzenb\"ock formula. For $E=0$ and $d\lambda=0$, these are the identities in \cite[Lemma~30, Eqs.~(30), (29)]{CC}. In this case, \eqref{roughresi} is also twice \cite[Eq.~(2.10)]{BGKWi}, prior to the substitution for $\Ric(X,\cdot)$ in \cite[Lemma~2.1, Eq.~(2.7)]{BGKWi}. For general $E$ and $\lambda$, apply $2\Div-d\tr$ to
\[\Ric+A_X+|m|^{-1}X^{\otimes2}=\lambda g+E.\]
Since $2\Div\Ric=dR_g$, only $A_X$ and $X^{\otimes2}$ remain on the left. Commuting covariant derivatives in the first term and expanding the second yields
\[ \begin{aligned}
  2\Div A_X-d\Div X&=\rough X^\flat+\Ric(X,\cdot),\\
  2\Div(X^{\otimes2})-d|X|^2
   &=2(\Div X)X^\flat+2\iota_X\Omega .
 \end{aligned}\]
On the right, $2\Div(\lambda g)-d(n\lambda)=-(n-2)d\lambda$, as in \eqref{roughresi}.

For the second identity, eliminate $\rough X^\flat$ from $\delta\Omega=-\rough X^\flat+d\Div X+\Ric(X,\cdot)$ by \eqref{roughresi}. Using $2A_X(X,\cdot)=\iota_X\Omega+d|X|^2$, the resulting term $2\Ric(X,\cdot)$ can be written in terms of $E(X,\cdot)$. Collecting the derivatives in $dF$ gives
\begin{align*}
 \delta\Omega+\left(1+\frac2m\right)\iota_X\Omega={}&|m|\,dF+2FX^\flat+(n-2+m)d\lambda+2E(X,\cdot)-2\Div E+d\tr E .
\end{align*}
Pairing with $V$ and integrating by parts yields \eqref{firstorder}.
\end{proof}

Taking $V=X$ eliminates $\Omega(X,V)$. For $E=0$ and $d\lambda=0$ we recover twice \cite[Eq.~(2.16)]{BGKWi} in \eqref{energyid}. With $E=0$ and variable $\lambda$, \eqref{energyid} also follows from \cite[Eqs.~(7) and~(24)]{CC} by integration by parts. In this case, the square in \eqref{square} is the one in \cite[Theorem~24, Eq.~(22)]{CC}.

\begin{lemma}\label{energies}
With the conventions above,
\begin{align}
 \|\nabla X\|_2^2-\int\lambda |X|^2+\frac{\|X\|_4^4}{|m|}
 &=\left(\frac12+\frac2{|m|}\right)\int |X|^2\Div X
     +(n-2)\int X(\lambda)\notag\\
 &\quad+\mathcal E_X(X)-\int E(X,X),\label{energyid}\\[2pt]
 \|\Omega\|_2^2+\left\|\Div X-\left(\frac12-\frac1m\right)|X|^2\right\|_2^2
 &-2\int\lambda |X|^2
 =\left(\frac12+\frac1m\right)^2\|X\|_4^4\notag\\
 &\quad+(n-2)\int X(\lambda)+\mathcal E_X(X).\label{square}
\end{align}
\end{lemma}

\begin{proof}
In the pairing of \eqref{roughresi} with $X$, $\Omega(X,X)=0$ and $2A_X(X,X)=X(|X|^2)$. Thus
\[\int\Ric(X,X)=\int \lambda |X|^2+\frac12\int |X|^2\Div X-\frac{\|X\|_4^4}{|m|}+\int E(X,X).\]
Substitution gives \eqref{energyid}. For \eqref{square}, set $V=X$ in \eqref{firstorder} and $u=|X|^2$, the term $-|m|\int\lambda\Div X=|m|\int X(\lambda)$ changes the coefficient of $\int X(\lambda)$ from $n-2+m$ to $n-2$. The remaining product from $F(2u-|m|\Div X)$ is
\[\frac{\Div X-u}{|m|}(2u-|m|\Div X)=-\left(\Div X-\left(\frac12-\frac1m\right)u\right)^2+\left(\frac12+\frac1m\right)^2u^2 .\]
\end{proof}

We take $\lambda=-1$ for the rest of this section. If $\|X\|_\infty\le M_0$ and $m\in I$, then
\begin{equation}\label{bdenergy}
 \|X\|_{H^1}\le C\big(\|E_m(X)\|_2+\|X\|_2\big),\qquad
 \Size(X)\le C\big(\|E_m(X)\|_2+\|X\|_{H^1}\big),
\end{equation}
with $C=C(n,I,M_0)$. In \eqref{energyid}, $\|X\|_4^2\le M_0\|X\|_2$ and $\|\Div X\|_2\le\sqrt n\|\nabla X\|_2$ allow us to absorb $\frac12\|\nabla X\|_2^2$ through Young's inequality. The second estimate follows from $\Ric_g+g=E_m(X)-A_X+\frac1m X^{\otimes2}$ and $|\Omega_X|\le\sqrt2|\nabla X|$.

At a maximum of $|X|^2$, we have $A_X(X,X)=0$. If $E_m(X)=0$ and $\Ric\ge-Kg$, then $|X|^4\le |m|(K-1)|X|^2$ there. For general $X$, one instead estimates the integral over $\{|X|^2>L\}$ for each $L>|m|(K-1)_+$.

\begin{lemma}\label{tail}
For $K\ge0$ and $L>|m|(K-1)_+$, we have
\begin{equation}\label{tailest}
 \int_{\{|X|^2>L\}}\big(|X|^4+|\nabla X|^2\big)\,d\mu\le C\big(\|E_m(X)\|_2+\|\defK\|_2\big)^2 ,
\end{equation}
where the constant depends on $n,m,K,L$ and is locally bounded in the indicated range.
\end{lemma}

\begin{proof}
In this proof, set $u=|X|^2$, $R=(K-1)_+$ and $f=|E_m(X)|+\defK$. Since $\Ric\ge-(K+\defK)g$, evaluation on $(X,X)$ and contraction with $g$ give, respectively,
\begin{equation}\label{point}
 \frac12 X(u)+u\left(\frac u{|m|}-R\right)\le uf,\qquad
 \Div X\le nR-\frac u{|m|}+nf .
\end{equation}
Choose $|m|R<L_0<L<N$ with $N>n|m|R$, and define
\[w(v)=\min\left\{1,\left(\frac{(v-L_0)_+}{N-L_0}\right)^n\right\},
 \qquad \Phi(v)=\int_0^v w(t)\,dt\quad(v\ge0).\]
The exponent $n$ in $w$ ensures that the trace satisfies
\[\Phi(v)\left(nR-\frac v{|m|}\right)_+\le w(v)v\left(\frac v{|m|}-R\right).\]
For $L_0<v<N$, we have
\[\Phi(v)=\frac{w(v)(v-L_0)}{n+1},\qquad\frac{v-L_0}{|m|}\le\frac v{|m|}-R,\qquad nR\le\frac{nv}{|m|}.\]
For $v\le L_0$, we have $w=\Phi=0$, while for $v\ge N$, we have $nR-\frac v{|m|}<0$.

After multiplication of the first inequality in \eqref{point} by $w(u)$, the derivative term is $\frac12 X(\Phi(u))$. Integration by parts brings in the second inequality of \eqref{point}. With $0\le\Phi(u)\le uw(u)$,
\begin{align*}
 \int wu\left(\frac u{|m|}-R\right)\le\int wuf+\frac12\int\Phi\Div X\le \left(1+\frac n2\right)\int wuf+\frac12\int wu\left(\frac u{|m|}-R\right).
\end{align*}
Since $\frac{u}{|m|}-R\ge\big(\frac1{|m|}-\frac R{L_0}\big)u$ wherever $w>0$, it follows from Cauchy--Schwarz that
\begin{equation}\label{wbound}
 \int wu^2\le C\|f\|_2^2 .
\end{equation}

For the derivative estimate, test \eqref{roughresi} with $V=w(u)X$. Since $w$ is Lipschitz, we may approximate $V$ in $H^1$ by smooth fields, and the chain rule gives
\[J=-\int\langle\rough X^\flat,V\rangle=\int\left(w|\nabla X|^2+\tfrac12w'|\nabla u|^2\right).\]
Using $\Ric(X,X)=E(X,X)-\frac12X(u)-\frac{u^2}{|m|}-u$ in this pairing and integrating $X(\Phi(u))$ by parts, we obtain
\begin{align*}
 J+\int w\left(u+\frac{u^2}{|m|}\right)=\int wE(X,X)+\int\left(\frac{\Phi}{2}+\frac{2wu}{|m|}\right)\Div X+\int E:(2A_V-(\Div V)g).
\end{align*}
In the first two integrals on the right, $|E(X,X)|\le uf$ and $\Phi\le uw$. By \eqref{point} and \eqref{wbound}, their sum is at most
\[C\int wu(f+R)\le C\|f\|_2\left(\int wu^2\right)^{1/2}+\frac{CR}{L_0}\int wu^2\le C\|f\|_2^2 .\]
For the last integral, $0\le w\le1$ and $0\le uw'\le C$ imply
\[\int|\nabla V|^2\le2\int\left(w^2|\nabla X|^2+u(w')^2|\nabla u|^2\right)\le CJ .\]
The Cauchy--Schwarz inequality in the pairing with $E$ yields
\[J\le C\|f\|_2^2+C\|E\|_2\sqrt J\le C\|f\|_2^2+\tfrac12J .\]
On $\{u>L\}$, we have $w(u)\ge w(L)>0$, so $w(L)\int_{\{u>L\}}(u^2+|\nabla X|^2)\,d\mu\le\int wu^2+J$. This gives \eqref{tailest} by \eqref{wbound}, with locally bounded constants on taking $L_0=\frac12(|m|R+L)$ and $N=1+L+n|m|R$.
\end{proof}

\begin{corollary}\label{cut}
Given $L>|m|(K-1)_+$, one can choose a smooth field $Y$ with $\|Y\|_\infty^2\le L$ such that
\begin{equation}\label{transfer}
\begin{aligned}
 \|X-Y\|_{H^1}+\|X^{\otimes2}-Y^{\otimes2}\|_2+\|E_m(Y)\|_2\le C\big(\|E_m(X)\|_2+\|\defK\|_2\big),
\end{aligned}
\end{equation}
\begin{equation}\label{transfer2}
 \Size(X)\le\Size(Y)+C\big(\|E_m(X)\|_2+\|\defK\|_2\big),
\end{equation}
the dependence of $C$ is as in Lemma~\ref{tail}.
\end{corollary}

\begin{proof}
Set $L'=\frac12\big(|m|(K-1)_++L\big)$. Choose $\theta\in C^\infty([0,\infty))$ with $0\le\theta\le1$, $|\theta'|\le\frac C{L-L'}$ and
\[\theta(v)=1\ \ (v\le L'),\qquad \theta(v)=0\ \ (v\ge L).\]
For $Y=\theta(|X|^2)X$, we have $\|Y\|_\infty^2\le L$, and $X-Y,\nabla(X-Y)$ vanish on $\{|X|^2\le L'\}$. On $\{|X|^2>L'\}$,
\[|X-Y|^2\le\frac{|X|^4}{L'},\qquad
 |\nabla(X-Y)|\le C|\nabla X|,\qquad
 |X^{\otimes2}-Y^{\otimes2}|\le |X|^2 .\]
At the level $L'$, \eqref{tailest} bounds all three differences. In view of
$E_m(Y)-E_m(X)=A_{Y-X}-\frac1m(Y^{\otimes2}-X^{\otimes2})$,
this proves \eqref{transfer}. The additional terms in \eqref{transfer2} are controlled by
$\|\Omega_X-\Omega_Y\|_2\le\sqrt2\|\nabla(X-Y)\|_2$ and $\|X\|_4^2=\|X^{\otimes2}\|_2$.
\end{proof}

\section{Stationary densities and finite observations}\label{prelim}

Assume \eqref{geometry} and $\lambda=-1$. With $Y$ from Corollary~\ref{cut} and the bounded drift $B=\frac2{|m|}Y$, adding $\nabla\chi$ to $AY$ in \eqref{firstorder} changes the coefficient of $|m|F$ by $-\Delta\chi+B(\chi)$. For any smooth $B$, the operators
\[v\longmapsto-\Delta v+B(v),\qquad
\rho\longmapsto-\Delta\rho-\Div(\rho B)\]
are adjoint in $L^2(d\mu)$. Thus $-\Delta\chi+B(\chi)=f$ is solvable precisely when $\int f\rho=0$, where $\rho$ is the positive stationary density solving $\Delta\rho+\Div(\rho B)=0$. The passage from $\int\rho|\nabla\chi|^2$ to the unweighted energy is controlled by $\frac{\max_M\rho}{\min_M\rho}$.

\subsection{Oscillation under the scalar heat flow}

Let $p_t(x,y)$ be the kernel of $P_t=e^{t\Delta}$ relative to $d\mu$. For $v>0$ with $\partial_t v=\Delta v$ and $f=\log v$, we use the Li--Yau inequality \cite{LY} in the form due to Bakry and Qian \cite{BQ}, also proved by Li and Xu \cite[Theorem~1.2, Eq.~(8) and Remark~1.2 of the preprint]{LX}.
\[|\nabla f|^2-\left(1+\frac{2Kt}{3}\right)\partial_t f\le \frac n{2t}\left(1+Kt+\frac{K^2t^2}{3}\right).\]
For $0\le x\le\frac12$, we have $\frac{3+3x+x^2}{3+2x}\le\frac65$ and $\frac{3}{3+2x}\ge\frac34$. Dividing by $1+\frac23Kt$ and applying these bounds at $x=Kt$ yields
\begin{equation}\label{lytime}
 |\nabla\log v|^2\le\frac43\partial_t\log v+\frac{4n}{5t}\qquad(Kt\le\tfrac12).
\end{equation}

\begin{proposition}\label{ratio}
Suppose $\Ric\ge-Kg$ and $\|B\|_\infty\le M_0$ for a smooth vector field $B$. Let $\rho>0$ satisfy $\Delta\rho+\Div(\rho B)=0$. For $t>0$ with $Kt\le\frac12$, set $ Q_t=\sqrt{\frac49M_0^2+\frac{4n}{5t}}$. Then one has
\begin{align}
 \left|\partial_t\log P_t\rho-\frac23M_0^2\right|&\le M_0 Q_t,\label{diffbound}\\
 \|\nabla\log P_t\rho\|_\infty&\le\frac23 M_0+Q_t,\label{gradbound}\\
 \log\frac{\max_M\rho}{\min_M\rho}
 &\le\left(\frac23 M_0+Q_t\right)\diam M+4M_0t\sqrt{\frac4{27}M_0^2+\frac{4n}{5t}} .\label{rhobound}
\end{align}
\end{proposition}

\begin{proof}
Fix $x\in M$ and put $a=\partial_t\log P_t\rho(x)$. Introduce the probability measure
\[d\nu(y)=\frac{p_t(x,y)\rho(y)}{P_t\rho(x)}\,d\mu(y).\]
Differentiating $P_t\rho(x)$ under the integral sign yields $a=\int_M\partial_t\log p_t(x,y)\,d\nu(y)$. On the other hand, integration by parts in $\partial_t P_t\rho=-P_t\Div(\rho B)$ gives
\[a=\int_M\langle\nabla_y\log p_t(x,y),B(y)\rangle\,d\nu(y).\]
Applying the Cauchy--Schwarz inequality and \eqref{lytime} in the $y$ variable, we get
\[a^2\le M_0^2\int_M|\nabla_y\log p_t(x,y)|^2\,d\nu(y)\le M_0^2\left(\frac43 a+\frac{4n}{5t}\right),\]
and completing the square yields $\big(a-\frac23 M_0^2\big)^2\le M_0^2 Q_t^2$, as in \eqref{diffbound}. Applied to $P_t\rho$ in the $x$ variable, \eqref{lytime} gives
\[|\nabla\log P_t\rho|^2\le\frac43\left(\frac23M_0^2+M_0Q_t\right)+\frac{4n}{5t}=\left(\frac23M_0+Q_t\right)^2 .\]
Subtracting \eqref{diffbound} at $x$ and $z$ cancels the constant $\frac23M_0^2$ and leaves
\[\left|\partial_v\log\frac{P_v\rho(x)}{P_v\rho(z)}\right|\le 2M_0Q_v,\qquad 0<v\le t .\]
Since $P_v\rho\to\rho$ uniformly as $v\to0^+$, integrating this inequality in $v$ and integrating the gradient bound along a minimizing geodesic from $z$ to $x$ gives
\[\log\rho(x)-\log\rho(z)\le\left(\frac23M_0+Q_t\right)d(x,z)+2M_0\int_0^t Q_v\,dv.\]
Substitute $v=tr^2$ and apply Cauchy--Schwarz on $[0,1]$ to find
\[\int_0^t Q_v\,dv=2t\int_0^1\sqrt{\frac49M_0^2r^2+\frac{4n}{5t}}\,dr\le2t\sqrt{\frac4{27}M_0^2+\frac{4n}{5t}} .\]
Taking $x,z$ at the extrema of $\rho$ proves \eqref{rhobound}.
\end{proof}

For the adjoint test field, the product to be estimated is $|\Omega_Y|\,|d\chi|$. We use the conjugate exponents $p_*=\frac{2n}{n+1}$ and $q_*=\frac{2n}{n-1}$, with a Sobolev constant independent of $\Vol_g M$.

\begin{lemma}\label{heat}
Under \eqref{geometry}, for $0<t\le1$, one has
\begin{align}
 \sup_{x,y}p_t(x,y)&\le Ct^{-n/2},\qquad
 \inf_{x,y}p_1(x,y)\ge c>0,\label{hk}\\
 \|P_t\Div B\|_\infty&\le Ct^{-1/2}\|B\|_\infty.\label{divheat}
\end{align}
For smooth functions $f$ and smooth tensors $U$, we have
\begin{equation}\label{sobolev}
 \|f-\textstyle\int f\|_2\le C\|df\|_2,\qquad
 \|U\|_{q_*}\le C(\|U\|_2+\|\nabla U\|_2),
\end{equation}
the constants depend only on $n,K,D$.
\end{lemma}

\begin{proof}
Applying the parabolic Harnack inequality \cite[Theorem~2.3]{LY} for $p_t(x,\cdot)$ with $\alpha=2$ at times $t$ and $2t$ with $0<t\le1$, we obtain
\[p_t(x,y)\le C\exp\left(\frac{Cd(y,z)^2}{t}\right)p_{2t}(x,z).\]
The kernel has unit mass. Integrating in $z$ over $B(y,\sqrt t)$ gives $p_t(x,y)\mu(B(y,\sqrt t))\le C$, while Bishop--Gromov comparison with $B(y,D+1)=M$ gives $\mu(B(y,\sqrt t))\ge ct^{n/2}$ \cite[Chap.~7]{Petersen}. For $t=\frac12$, integrating in $y$ over $M$ yields $1\le Cp_1(x,z)$.

For $Kt\le\frac12$, multiply \eqref{lytime} by $p_t(x,y)$ and integrate in $y$. Since $\int_M\partial_t p_t(x,y)\,d\mu(y)=0$, Cauchy--Schwarz gives
\[\left(\int_M|\nabla_y p_t(x,y)|\,d\mu(y)\right)^2\le\int_M p_t(x,y)|\nabla_y\log p_t(x,y)|^2\,d\mu(y)\le\frac{4n}{5t}.\]
Integration by parts in $P_t\Div B$ gives \eqref{divheat} for $t\le t_0=\frac1{2(1+K)}$. For $t_0<t\le1$, the same bound follows from $\|P_{t-t_0}P_{t_0}\Div B\|_\infty\le\|P_{t_0}\Div B\|_\infty$.

Combining the symmetry of $p_1$, the lower bound in \eqref{hk} and $1-e^{-v}\le v$ for $v\ge0$, we have
\[c\left\|f-\textstyle\int f\right\|_2^2\le \frac12\iint p_1(x,y)|f(x)-f(y)|^2\,d\mu(x)d\mu(y)=\langle f,(1-P_1)f\rangle_{L^2}\le\|df\|_2^2 ,\]
the constant is independent of $\Vol_g M$, as one can also deduce from Andrews and Clutterbuck \cite[Theorem~2]{AC} with curvature parameter $-\frac K{n-1}$. By contrast, Yau's isoperimetric bound \cite[p.~504]{Yau}, in the form given by Croke \cite[Theorem~5]{Croke}, depends on the volume.

Interpolating $\|P_t\|_{2\to\infty}\le Ct^{-n/4}$ from \eqref{hk} with $\|P_t\|_{2\to2}\le1$ and using $P_t=P_1P_{t-1}$ for $t\ge1$, gives $\|P_t\|_{2\to q_*}\le C\max\{t^{-1/4},1\}$. In the spectral formula
\[(1-\Delta)^{-1/2}f=\frac1{\sqrt\pi}\int_0^\infty e^{-t}t^{-1/2}P_tf\,dt\]
the integrand has $L^{q_*}$ norm bounded by $Ce^{-t}(t^{-3/4}+t^{-1/2})\|f\|_2$. Thus
\[\|f\|_{q_*}\le C\|(1-\Delta)^{1/2}f\|_2=C\big(\|f\|_2^2+\|df\|_2^2\big)^{1/2}.\]
Applying this inequality to $(|U|^2+\eps^2)^{1/2}$, whose gradient has norm at most $|\nabla U|$, and letting $\eps\to0^+$ proves \eqref{sobolev}.
\end{proof}

\subsection{Construction of the adjoint test field}

\begin{lemma}\label{density}
Let $B$ be smooth and $\|B\|_\infty\le M_0$. There is a unique smooth positive $\rho$ satisfying
\[\Delta\rho+\Div(\rho B)=0,\qquad \int\rho=1.\]
Under \eqref{geometry}, one has
\begin{equation}\label{rhoest}
 c\le\rho\le C,\qquad \|\rho-1\|_{H^1}\le C\|B\|_2 .
\end{equation}
For smooth $f$ with $\int f\rho=0$, there is a unique solution of
\begin{equation}\label{adj}
 -\Delta\chi+B(\chi)=f,\qquad \int\chi\rho=0 .
\end{equation}
It satisfies $\|\chi\|_{H^2}\le C\|f\|_2$, where the $H^2$ norm includes the covariant Hessian. The constants depend only on $n,K,D,M_0$.
\end{lemma}

\begin{proof}
Following Dunajski and Lucietti \cite[Lemma~2.2]{DL}, let $\rho$ be a positive principal eigenfunction of $-\Delta-\Div(B\,\cdot)$ as in \cite[Eq.~(2.6)]{CD}. By \cite[Lemma~4.1]{AMS}, the eigenfunction is unique up to a scalar multiple. With $\int\rho=1$, its eigenvalue equals $-\int\Div(\nabla\rho+\rho B)=0$.

With $t=\frac{1}{2(1+K)}$ in \eqref{rhobound}, the normalization $\int\rho=1$ yields the pointwise bounds in \eqref{rhoest}. Dividing the stationary equation by $\rho$ gives, for $\ell=\log\rho$,
\[\Delta\ell=-\Div B-B(\ell)-|\nabla\ell|^2.\]
Integrating yields $\|d\ell\|_2^2=-\int B(\ell)\le\|B\|_2\|d\ell\|_2$. Hence $\|d\rho\|_2\le\|\rho\|_\infty\|B\|_2$, and $\|\rho-1\|_2\le C\|d\rho\|_2$ by \eqref{sobolev}.

It follows from the strong maximum principle that $\ker(-\Delta+B)=\mathbb R$ on functions. Since $\rho$ spans the adjoint kernel, the compatibility condition in the Fredholm alternative is precisely $\int f\rho=0$. Testing \eqref{adj} against $\rho\chi$ cancels the mixed terms, whose sum is $\frac12\int\langle\nabla\rho+\rho B,\nabla(\chi^2)\rangle=0$. Thus
\[\int\rho|\nabla\chi|^2=\int\rho f\chi .\]
Since $\int\chi\rho=0$, we have $\int\rho\chi^2\le\int\rho(\chi-\int\chi)^2$. By \eqref{rhoest} and \eqref{sobolev}, $\|\chi\|_{H^1}\le C\|f\|_2$, and hence $\|\Delta\chi\|_2\le M_0\|d\chi\|_2+\|f\|_2$. Integrating the Bochner formula \cite[Chap.~3]{LiGeo} gives
\begin{equation}\label{boch}
 \|\nabla^2\chi\|_2^2=\|\Delta\chi\|_2^2-\int\Ric(\nabla\chi,\nabla\chi)\le\|\Delta\chi\|_2^2+K\|d\chi\|_2^2 .
\end{equation}
\end{proof}

For the rest of this section, let $m\in I$ and $\|Y\|_\infty\le M_0$. We apply \eqref{firstorder} with $X=Y$, so $F=-1+\frac{\Div Y-|Y|^2}{|m|}$ and $E=E_m(Y)$. Constants may depend on $n,I,K,D,M_0$.

For the drift $\frac{2}{|m|}Y$, denote the density in Lemma~\ref{density} by $\Theta$ and set
\begin{equation}\label{theta}
 \Delta\Theta+\frac2{|m|}\Div(\Theta Y)=0,\qquad \int\Theta=1,\qquad
 h=\Theta^{|m|/2},\qquad Z=Y+\nabla\log h .
\end{equation}
As $\Div(\Theta Z)=0$, for every smooth $b$ on $(0,\infty)$, we have
\[\int b(\Theta)Z(\log h)=\int\Theta Z(J(\Theta))=0,\qquad
J'(v)=\frac{|m|b(v)}{2v^2}.\]
Taking $b(v)=v$ and $b(v)=v^{|m|/2}$ and writing $Y=Z-\nabla\log h$ gives
\begin{equation}\label{canc}
 \int\Theta\langle Y,Z\rangle=\int\Theta|Z|^2,\qquad
 \int h\langle Y,Z\rangle=\int h|Z|^2 .
\end{equation}
For the second weight, $\nabla h=h\nabla\log h$, so
\begin{equation}\label{hpair}
 \int h(\Div Y-|Y|^2)=-\int h\langle Y,Z\rangle=-\int h|Z|^2 .
\end{equation}
To use \eqref{hpair} in \eqref{firstorder}, we set the coefficient of $F$ as $|m|(c_h-h)$. The constant $c_h$ is fixed by the compatibility condition $\int\Theta f=0$ in the adjoint equation \eqref{adj}.

\begin{proposition}\label{adjtest}
Choose $A\ge1$ uniformly so that $A\Theta\ge h$ by \eqref{rhoest}, and put
\[c_h=\int\Theta h+\frac{2A}{|m|}\int\Theta|Z|^2 .\]
There is a smooth function $\chi$ of zero $\Theta$-mean such that $V=AY+\nabla\chi$ satisfies
\begin{equation}\label{V}
 -\Div V+\frac2{|m|}\langle Y,V\rangle=c_h-h,\qquad
 \|\chi\|_{H^2}\le C\|Y\|_{H^1}.
\end{equation}
For this test field, one has
\begin{equation}\label{master}
\begin{aligned}
 &A\|\Omega_Y\|_2^2+c_h\|Y\|_2^2
   +|m|\int(\Theta-1)h+\int(2A\Theta-h)|Z|^2\\
 &\qquad=-\left(1+\frac2m\right)\int\Omega_Y(Y,\nabla\chi)+\mathcal E_Y(V).
\end{aligned}
\end{equation}
In particular, we have
\begin{equation}\label{coerc}
 \|Y\|_{H^1}\le C\left(\|E_m(Y)\|_2+\left|1+\frac2m\right|\|\Omega_Y\|_{p_*}\right).
\end{equation}
\end{proposition}

\begin{proof}
For $V=AY+\nabla\chi$, the equation in \eqref{V} reduces to \eqref{adj} with $B=\frac2{|m|}Y$ and
\[f=c_h-h+A\Div Y-\frac{2A}{|m|}|Y|^2.\]
By \eqref{theta} and \eqref{canc},
\[\int\Theta\left(-\Div Y+\frac2{|m|}|Y|^2\right)=\frac2{|m|}\int\Theta\langle Z,Y\rangle=\frac2{|m|}\int\Theta|Z|^2 .\]
Thus $\int\Theta f=0$ by the choice of $c_h$, and $\int\Theta|Z|^2\le\int\Theta|Y|^2$ by Cauchy--Schwarz. On the range in \eqref{rhoest}, the derivative of $v^{|m|/2}$ is uniformly bounded. Since $\int\Theta=1$ and $\|\Theta-1\|_2\le C\|Y\|_2$,
\[\|h-1\|_2+\left|\int\Theta h-1\right|\le C\|Y\|_2 .\]
It follows that $|c_h-1|\le C(\|Y\|_2+\|Y\|_2^2)$. With $\|Y\|_2^2\le\|Y\|_4^2\le M_0\|Y\|_2$, this yields $\|f\|_2\le C\|Y\|_{H^1}$, so Lemma~\ref{density} supplies $\chi$ with the bound in \eqref{V}.

For this $V$, we have $dV^\flat=A\Omega_Y$ and $\Omega_Y(Y,V)=\Omega_Y(Y,\nabla\chi)$. By \eqref{hpair}, the remaining integral is
\begin{align*}
 |m|\int F(c_h-h)
 &=-|m|\left(c_h-\int h\right)-c_h\|Y\|_2^2+\int h|Z|^2\\
 &=-|m|\int(\Theta-1)h-c_h\|Y\|_2^2-\int(2A\Theta-h)|Z|^2 .
\end{align*}
Substitution in \eqref{firstorder} gives \eqref{master}. By Jensen inequality, we have $c_h\ge\int\Theta^{1+|m|/2}\ge1$. Since $h=\Theta^{|m|/2}$ and $\int\Theta=1$,
\[\int(\Theta-1)h=\int(\Theta-1)(h-1)\ge0 .\]
Our choice of $A$ ensures $2A\Theta-h\ge A\Theta$. For the two terms on the right of \eqref{master}, \eqref{error}, \eqref{V} and \eqref{sobolev} give
\begin{align*}
 |\mathcal E_Y(V)|&\le C\|E_m(Y)\|_2\|Y\|_{H^1},\\
 \left|\int\Omega_Y(Y,\nabla\chi)\right|
 &\le M_0\|\Omega_Y\|_{p_*}\|d\chi\|_{q_*}\le C\|\Omega_Y\|_{p_*}\|Y\|_{H^1}.
\end{align*}
The left side of \eqref{master} dominates $\|Y\|_2^2$, so \eqref{bdenergy} implies
\[\|Y\|_{H^1}^2\le C\|E_m(Y)\|_2^2+C\left(\|E_m(Y)\|_2+\left|1+\frac2m\right|\|\Omega_Y\|_{p_*}\right)\|Y\|_{H^1}.\]
Absorbing $\frac12\|Y\|_{H^1}^2$ yields \eqref{coerc}.
\end{proof}

\subsection{High frequencies and finite observations}

Passing from $e_j$ to $\lambda_j^{-1/2}\delta e_j$ reduces the curvature term in the Bochner formula to $\Ric$. For the full spectrum of forms under curvature and Sobolev bounds, see Li \cite{LiSpec}.

\begin{proposition}\label{split}
Under \eqref{geometry}, for every smooth $X$ and $m\in I$, one can write $\Omega_X=\omega_0+\omega_1$ with exact two-forms satisfying
\begin{equation}\label{spliteq}
 \|\omega_0\|_2\le C \|E_m(X)\|_2,\qquad
 \|H_2^{1/2}\omega_1\|_2\le C\big(\|\Omega_X\|_2+\|E_m(X)\|_2\big).
\end{equation}
Here $C$ depends only on $n,I,K,D$. An exact two-form $\omega$ has Hodge energy $\|H_2^{1/2}\omega\|_2^2=\|\delta\omega\|_2^2$ since $d\omega=0$. For $\Lambda\ge1$, we have
\begin{equation}\label{high}
 \|(1-\Pi_\Lambda)\Omega_X\|_2\le C\big(\Lambda^{-1/2}\|\Omega_X\|_2+\|E_m(X)\|_2\big).
\end{equation}
For $t>0$,
\begin{equation}\label{loss}
 0\le\|\Omega_X\|_2^2-\|e^{-tH_2}\Omega_X\|_2^2\le C\big(t\|\Omega_X\|_2^2+\|E_m(X)\|_2^2\big).
\end{equation}
\end{proposition}

\begin{proof}
Suppose $\|Y\|_\infty\le M_0$. For $e_j$ in \eqref{projection}, we normalize $\delta e_j$ by setting $\xi_j=\lambda_j^{-1/2}\delta e_j$ (see \cite[Section~2, between Eqs.~(5) and~(6)]{CES} for the spectral correspondence). Since $d\delta e_j=\lambda_je_j$ and $H_1\delta=\delta H_2$,
\[d\xi_j=\sqrt{\lambda_j}e_j,\qquad
 H_1\xi_j=\lambda_j\xi_j,\qquad
 \int\langle\xi_i,\xi_j\rangle=\delta_{ij}.\]
For $V^\flat=\xi_j$, we have $\Div V=-\delta\xi_j=0$. With $E=E_m(Y)$, \eqref{firstorder} reads
\begin{equation}\label{modes}
 \sqrt{\lambda_j}\langle\Omega_Y,e_j\rangle_{L^2}=\alpha_j+\beta_j,\quad
 \alpha_j=\langle U,\xi_j\rangle_{L^2},\quad
 \beta_j=2\int E:A_{\xi_j},
\end{equation}
where $U=-\big(1+\frac2m\big)\iota_Y\Omega_Y+2FY^\flat+2E(Y,\cdot)$. From $F=-1+\frac{\Div Y-|Y|^2}{|m|}$ and $\|Y\|_\infty\le M_0$, we find
\[\|U\|_2\le C\big(\|Y\|_{H^1}+\|E_m(Y)\|_2\big),\]
using $\|(\Div Y)Y\|_2\le\sqrt n M_0\|\nabla Y\|_2$. For any finite sum $\xi=\sum_{\lambda_j>1}c_j\xi_j$, the integrated Bochner formula gives
\[\|\nabla\xi\|_2^2\le\sum_{\lambda_j>1}(\lambda_j+K)c_j^2 .\]
In $\sum c_j\beta_j=2\int E:A_\xi$, we take $c_j=\lambda_j^{-1}\beta_j$ for $1<\lambda_j\le R$ and zero otherwise. The Bochner bound becomes $\|\nabla\xi\|_2^2\le(1+K)\sum c_j\beta_j$. Applying the Cauchy--Schwarz inequality and letting $R\to\infty$ yields
\[\sum_{\lambda_j>1}\lambda_j^{-1}|\beta_j|^2\le4(1+K)\|E_m(Y)\|_2^2 .\]
Set $\omega_0^Y=\sum_{\lambda_j>1}\lambda_j^{-1/2}\beta_je_j$ and $\omega_1^Y=\Omega_Y-\omega_0^Y$, by \eqref{modes},
\[\begin{aligned}
\|H_2^{1/2}\omega_1^Y\|_2^2=\sum_{\lambda_j\le1}\lambda_j|\langle\Omega_Y,e_j\rangle_{L^2}|^2+\sum_{\lambda_j>1}|\alpha_j|^2\le\|\Omega_Y\|_2^2+\|U\|_2^2 .
 \end{aligned}\]
For $Y$, combine \eqref{coerc} with $\|\Omega_Y\|_{p_*}\le\|\Omega_Y\|_2$ to get \eqref{spliteq}. Both series converge in every Sobolev norm, since $\beta_j=-2\langle\Div E,\xi_j\rangle_{L^2}$ and both $\Div E$ and $U$ are smooth.

For general $X$, truncate at $L=1+(K-1)_+\max_{m\in I}|m|$ as in Corollary~\ref{cut}. Since $\defK=0$, \eqref{transfer} bounds $\Omega_X-\Omega_Y$ in $L^2$ by $C\|E_m(X)\|_2$, so $\omega_0=\Omega_X-\Omega_Y+\omega_0^Y$ and $\omega_1=\omega_1^Y$ satisfy \eqref{spliteq}. By the spectral theorem,
\[\begin{aligned}
 \|(1-\Pi_\Lambda)\Omega_X\|_2
 &\le \|\omega_0\|_2+\Lambda^{-1/2}\|H_2^{1/2}\omega_1\|_2,\\
 \|(1-e^{-2tH_2})^{1/2}\Omega_X\|_2
 &\le \|\omega_0\|_2+\sqrt{2t}\,\|H_2^{1/2}\omega_1\|_2 .
 \end{aligned}\]

The first line gives \eqref{high}. For the second, we use $1-e^{-2t\lambda_j}\le\min\{1,2t\lambda_j\}$. Squaring yields \eqref{loss} for $0<t\le1$, while for $t\ge1$ the difference is bounded by $\|\Omega_X\|_2^2$.
\end{proof}

\begin{proof}[Proof of Theorem~\ref{obs}]

For $Y$ as in Proposition~\ref{split}, \eqref{coerc} and \eqref{bdenergy} control $\Size(Y)$. Transferring the estimate to $X$ by \eqref{transfer}--\eqref{transfer2} yields
\begin{equation}\label{pstar}
 \Size(X)\le C\big(\|E_m(X)\|_2+\left|1+\frac2m\right|\|\Omega_X\|_{p_*}\big).
\end{equation}
Here $\|\Omega_X-\Omega_Y\|_{p_*}\le\|\Omega_X-\Omega_Y\|_2$ and $1+\frac2m$ is bounded on $I$. For $p\ge p_*$ we may simply use $\|\Omega_X\|_{p_*}\le\|\Omega_X\|_p$. If $0<p<p_*$, choose $0<\alpha<1$ with $\frac1{p_*}=\frac\alpha p+\frac{1-\alpha}2$. From H\"older's inequality, we obtain
\[\left|1+\frac2m\right|\|\Omega_X\|_{p_*}\le\big(\left|1+\frac2m\right|\|\Omega_X\|_p\big)^\alpha \big(\left|1+\frac2m\right|\|\Omega_X\|_2\big)^{1-\alpha}.\]
The exponents $\frac{p}{\alpha p_*}$ and $\frac{2}{(1-\alpha)p_*}$ exceed one even when $p<1$. Applying Young's inequality and absorbing $\frac12\|\Omega_X\|_2$ into $\Size(X)$ proves the estimate with $C_p$.

For the finite projection in \eqref{main}, split $\Omega_X$ at $\Lambda\ge1$. By \eqref{high},
\[\|\Omega_X\|_{p_*}\le\|\Omega_X\|_2\le\|\Pi_\Lambda\Omega_X\|_2+C\left(\Lambda^{-1/2}\|\Omega_X\|_2+\|E_m(X)\|_2\right).\]
The coefficient of $\|\Omega_X\|_2$ on the right of \eqref{pstar} is at most $C\Lambda^{-1/2}\max_{m\in I}|1+\frac2m|$. Fix $\Lambda=\Lambda_0$ so that this is at most $\frac12$, and absorb the term into $\Size(X)$.

The isometry $e_j\mapsto\xi_j$ in Proposition~\ref{split} preserves the eigenvalues, so it suffices to count one-form eigenmodes. Under $\Ric\ge-Kg$,
\[|e^{-tH_1}\xi|\le e^{Kt}P_t|\xi|\]
by semigroup domination \cite[pp.~31--32]{HSU}, \cite[Lemma~3.6]{BDG}. Apply this to a local unit covector field multiplied by a smooth approximation to the point mass at $y$. In the limit, the heat kernel on one-forms at $(x,y)$ has operator norm at most $e^{Kt}p_t(x,y)$. On the diagonal its trace is at most $n e^{Kt}p_t(x,x)$, so \eqref{hk} gives, for $0<t\le1$,
\[e^{-t\Lambda}\rank\Pi_\Lambda\le\tr(e^{-tH_1})\le n e^{Kt}\int_M p_t(x,x)\,d\mu(x)\le Ct^{-n/2}.\]
At $t=(1+\Lambda)^{-1}$, the factor $e^{-t\Lambda}$ is bounded below by $e^{-1}$.

For \eqref{small}, the case of small $\|X\|_2$ is independent of $p$. Using $\|Y\|_4^2\le M_0\|Y\|_2$ to bound the residual term in \eqref{energyid} for $Y$ leaves
\[\|Y\|_{H^1}^2\le C\big(\|Y\|_4^2+\|E_m(Y)\|_2\big)\|Y\|_{H^1}.\]
By H\"older's inequality and \eqref{sobolev},
\[\|Y\|_4^2\le\|Y\|_{2n}\|Y\|_{q_*}\le C M_0^{1-1/n}\|Y\|_2^{1/n}\|Y\|_{H^1}.\]
As $|Y|\le|X|$, these two bounds imply
\[\|Y\|_{H^1}\le C\|X\|_2^{1/n}\|Y\|_{H^1}+C\|E_m(Y)\|_2 .\]
Fix $\delta>0$ so that $C\delta^{1/n}\le\frac12$. For $\|X\|_2\le\delta$, the first term can be absorbed, and \eqref{bdenergy} and \eqref{transfer}--\eqref{transfer2} yield $\Size(X)\le C\|E_m(X)\|_2$.

The constant can be made independent of $p$ by spliting the integral of $|\Omega_X|^{p_*}$ over $U_\tau=\{|\Omega_X|>\tau\}$ and its complement, where $0<\tau<1$. Since $\frac1{p_*}-\frac12=\frac1{2n}$,
\begin{equation}\label{measure}
 \|\Omega_X\|_{p_*}\le\tau+\mu(U_\tau)^{1/(2n)}\|\Omega_X\|_2.
\end{equation}
Choose $0<\beta\le1$ so that $C\beta^{1/(2n)}\max_{m\in I}|1+\frac2m|\le\frac12$, with $C$ from \eqref{pstar}. Combining \eqref{measure} with \eqref{pstar} when $\mu(U_\tau)\le\beta$, or using \eqref{main} when $\|\low\Omega_X\|_2\le\tau$, gives the same bound
\[\Size(X)\le C_1\big(\|E_m(X)\|_2+\tau\big),\qquad C_1=C_1(n,I,K,D).\]

Choose $\tau\in(0,1)$ with $2C_1\tau\le\delta$ and take $\eps_p=\tau\beta^{1/p}$. If $\|\Omega_X\|_p\le\eps_p$, then $\mu(U_\tau)\le\tau^{-p}\|\Omega_X\|_p^p\le\beta$. Thus under \eqref{small}, either $\|E_m(X)\|_2\le\tau$ and $\|X\|_2\le2C_1\tau\le\delta$, or $\|E_m(X)\|_2>\tau$ and $\Size(X)\le2C_1\|E_m(X)\|_2$.
\end{proof}

\begin{corollary}\label{smoothed}
Assume \eqref{geometry} and $m\in I$. There are $\tau,\beta>0$ depending only on $n,I,K,D$ such that $\Size(X)\le C \|E_m(X)\|_2$ whenever $\mu\{|\Omega_X|>\tau\}\le\beta$. For a sequence satisfying \eqref{geometry} with $m_j\in I$, write $d\mu_j=\frac{dV_{g_j}}{\Vol_{g_j}M_j}$. If $\mu_j\{|\Omega_{X_j}|>a\}\to0$ for every $a>0$, the estimate holds for all sufficiently large $j$. For fixed $t>0$ or $\alpha>0$, one may replace $\|\low\Omega_X\|_2$ in \eqref{main} by either
\[\|e^{-tH_2}\Omega_X\|_2\quad\text{or}\quad\|(1+H_2)^{-\alpha/2}\Omega_X\|_2 ,\]
with constants depending also on $t$ or $\alpha$ respectively. For an estimate involving only $X^\flat$, put
\[\operatorname{dist}_{L^1}(X^\flat,\ker d)=\inf\big\{\|X^\flat-\xi\|_1:\ \xi\in C^\infty(T^*M),\ d\xi=0\big\}.\]
Then
\[\Size(X)\le C\big(\|E_m(X)\|_2+\left|1+\frac2m\right|\operatorname{dist}_{L^1}(X^\flat,\ker d)\big).\]
If $\operatorname{dist}_{L^1}(X^\flat,\ker d)\le\eps$, then $\Size(X)\le C \|E_m(X)\|_2$. Here $C$ and $\eps>0$ depend only on $n,I,K,D$.
\end{corollary}

\begin{proof}
The assertion about $\mu(U_\tau)$ follows from the proof of \eqref{small}. For $0<\lambda_j\le\Lambda_0$, we have
\[e^{-t\lambda_j}\ge e^{-t\Lambda_0},\qquad(1+\lambda_j)^{-\alpha/2}\ge(1+\Lambda_0)^{-\alpha/2}.\]
Applying these bounds to the coefficients in \eqref{projection} gives the two alternatives in \eqref{main}.

For $\xi_j$ as in \eqref{modes} with $\lambda_j\le\Lambda_0$, the heat estimate on one-forms at $t=(1+\Lambda_0)^{-1}$, together with \eqref{hk}, gives
\[\|\xi_j\|_\infty\le e^{(\lambda_j+K)t}\|P_t|\xi_j|\|_\infty\le C\|\xi_j\|_2=C .\]
For any smooth closed one-form $\xi$,
\[\langle\Omega_X,e_j\rangle_{L^2}=\sqrt{\lambda_j}\,\langle X^\flat-\xi,\xi_j\rangle_{L^2}.\]
Each coefficient in the projection is bounded by $C\|X^\flat-\xi\|_1$. The rank bound controls the number of terms in the sum, so the constant is uniform, and taking the infimum over $\xi$ yields
\[\|\low\Omega_X\|_2\le C\operatorname{dist}_{L^1}(X^\flat,\ker d).\]
Combining this with \eqref{main} and \eqref{small} for $p=2$ proves the assertion.
\end{proof}

\section{Two weights for the stationary density}\label{weighted}

Let $\Psi$ be the positive solution of \eqref{psi}, which exists by Lemma~\ref{density} even without \eqref{geometry}. Put
\[f=\log\Psi,\qquad W=\Psi^{2/m}(X+\nabla f),\qquad q=W(f).\]
For $\Gamma=\Psi^{2/m}$, Colling and Dunajski's vector field in \cite[Eqs.~(2.1), (2.6)]{CD} is $\frac2m W$. From \eqref{psi}, we have
\begin{equation}\label{divW}
 X=\Psi^{-2/m}W-\nabla f,\qquad\Div(\Psi^{1-2/m}W)=0,\qquad \Div W=-\left(1-\frac2m\right)q .
\end{equation}
Unless otherwise specified we take $\lambda=-1$ and write $E=E_m(X)$.

\subsection{The gradient equation and Yano's formula}

Write $A_W^0=A_W-\frac{\Div W}{n}g$ for the trace-free part. By \eqref{divW},
\begin{equation}\label{Hcoef}
 Q=|A_W|^2-\frac{2-m}{m^2}q^2=|A_W^0|^2+\frac{(2-m)(2-m-n)}{nm^2}q^2 .
\end{equation}

\begin{proposition}\label{two}
For every smooth pair $(g,X)$,
\begin{align}
 \int\Psi^{1-2/m} Q
 &=\int\Psi E:\left(A_W+\frac q{|m|}g\right),\label{d1}\\
 \int\Psi\left(\frac12|dW^\flat|^2+|W|^2+\frac{\Psi^{-4/m}}{|m|}|W|^4+\frac{2}{m^2}q^2\right)
 &=\int\Psi Q+\int\Psi E(W,W).\label{d2}
\end{align}
When $E=0$, \eqref{d1} agrees with \cite[Eq.~(2.7)]{CD} after the constant rescaling of the field.
\end{proposition}

\begin{proof}
Substitute $X=\Psi^{-2/m}W-\nabla f$ from \eqref{divW}. Since $d(\Psi^{-2/m})=-\frac2m\Psi^{-2/m}df$, the terms in $df\otimes W^\flat+W^\flat\otimes df$ cancel between $A_X$ and $-\frac1m X^{\otimes2}$, leaving
\begin{equation}\label{WE}
 E=E_m(-\nabla f)+\Psi^{-2/m} A_W+
\frac{\Psi^{-4/m}}{|m|}W^{\otimes2}.
\end{equation}
Keeping $W$ fixed, we apply \eqref{firstorder} to the field $-\nabla f$ with $V=\Psi W$. Since $d(-df)=0$ and
\[2\langle-\nabla f,V\rangle-|m|\Div V=-2\Psi q-|m|\frac2m\Psi q=0 ,\]
we have $\mathcal E_{-\nabla f}(\Psi W)=0$. In \eqref{error}, contracting $2A_{\Psi W}-2\Psi A_W=d\Psi\otimes W^\flat+W^\flat\otimes d\Psi$ with $E_m(-\nabla f)$ cancels $2E_m(-\nabla f)(-\nabla f,\Psi W)$, so
\[\int\Psi E_m(-\nabla f):\left(A_W+\frac q{|m|}g\right)=0.\]
For the last term in \eqref{WE}, integrate by parts, using
$\Div(\Psi^{1-4/m}W)=-\frac2m\Psi^{1-4/m}q$ to obtain
\[\int\Psi^{1-4/m}\left(\tfrac12 W(|W|^2)+\frac{q}{|m|}|W|^2\right)=0 .\]
Contracting the middle term of \eqref{WE} gives \eqref{d1}, since $A_W:(A_W+\frac q{|m|}g)=Q$.

For \eqref{d2}, replace $2|A_W|^2-|\nabla W|^2$ by $\nabla_iW_j\nabla^jW^i$ in Yano's integral formula \cite[Eq.~(1.7)]{LL}. Polarization in $W$ and $V$ gives
\[\int\nabla_i W_j\,\nabla^j V^i=\int\big((\Div W)(\Div V)-\Ric(W,V)\big).\]
With $V=\Psi W$, the derivative of $\Psi$ contributes one term on each side, giving
\begin{equation}\label{yano}
\begin{aligned}
 \int\Psi\left(|A_W|^2-\tfrac12|dW^\flat|^2\right)=\int\Psi\big[(\Div W)(\Div W+q)-\Ric(W,W)-\langle\nabla f,\nabla_W W\rangle\big].
\end{aligned}
\end{equation}
In the expansion of $-\Ric=g+A_X+\frac{1}{|m|}X^{\otimes2}-E$, the integral involving $A_X$ becomes, after integration by parts,
\[\int\Psi A_X(W,W)=-\int\Psi\big[(\Div W+q)\langle X,W\rangle+\langle X,\nabla_W W\rangle\big].\]
The two terms involving $\nabla_W W$ sum to $-\frac12\int\Psi^{1-2/m}W(|W|^2)=0$. Since $\langle X,W\rangle=\Psi^{-2/m}|W|^2-q$, we have
\begin{align*}
(\Div W+q)(\Div W-\langle X,W\rangle)+\frac{\langle X,W\rangle^2}{|m|}=\left(\frac4{m^2}+\frac1{|m|}\right)q^2+\frac{\Psi^{-4/m}}{|m|}|W|^4 .
\end{align*}
The mixed terms in $q|W|^2$ cancel. Writing the coefficient $\frac4{m^2}+\frac1{|m|}$ as $\frac{2-m}{m^2}+\frac2{m^2}$, the first term combines with $|A_W|^2$ to give $Q$ in \eqref{Hcoef}, and $\frac2{m^2}$ remains in \eqref{d2}.
\end{proof}

At $n=3$, $m=-1$ and $E=0$, \eqref{d1} gives $\int\Psi^3|A_W^0|^2=0$, so $A_W^0=0$ and $Q=0$. In \eqref{d2}, we are left with
\[\int\Psi\left(\tfrac12|dW^\flat|^2+|W|^2+\Psi^4|W|^4+2q^2\right)=0 .\]
In the range $-1<m<0$, the term $-\frac{(2-m)(1+m)}{3m^2}q^2$ in $Q$ is negative when $q\ne0$. Since \eqref{d1} and \eqref{d2} use different weights, this term cannot be discarded when the two integrals are compared.

\subsection{Comparison of the weights and control of the gradient}

Set $\Psi_-=\min_M\Psi$, the ratio $(\frac{\Psi}{\Psi_-})^{-2/m}$ is at least one. Factoring the minimum of $\Psi^{-2/m}$ out of the first weight gives
\begin{align}
 \int\Psi Q
 &=\Psi_-^{2/m}\int\Psi^{1-2/m}Q
 -\int\Psi\left[\left(\frac{\Psi}{\Psi_-}\right)^{-2/m}-1\right]Q\notag\\
 &\le\Psi_-^{2/m}\int\Psi E:\left(A_W+\frac q{|m|}g\right)
       +\frac{\mathcal A_m(\Psi)}{nm^2}\int\Psi q^2 .
 \label{weightcomp}
\end{align}
Here we used \eqref{d1} in the first integral and the following bounds in the second,
\[0\le\left(\frac{\Psi}{\Psi_-}\right)^{-2/m}-1\le B_\Psi^{-2/m}-1,\qquad- Q\le\frac{(2-m)(n-2+m)_+}{nm^2}q^2\]
which follow from the definition of $B_\Psi$ and \eqref{Hcoef}. Write
\[R_W=|W|^2+\frac{\Psi^{-4/m}}{|m|}|W|^4,\qquad \omega=\frac{(\mathcal A_m(\Psi)-2n)_+}{nm^2}.\]
When $E=0$, the two $q^2$ terms in \eqref{d2} and \eqref{weightcomp} combine to give
\begin{equation}\label{wexact}
 \int\Psi\left(\tfrac12|dW^\flat|^2+R_W\right)\le\omega\int\Psi q^2 .
\end{equation}
If $\mathcal A_m(\Psi)\le2n$, then $\omega=0$ and $W=0$. To reach the larger threshold in \eqref{oscexact}, the pointwise estimate uses the quadratic and quartic terms of $R_W$ together
\begin{equation}\label{qpoint}
 q=\Psi^{-2/m}|W|^2-\langle X,W\rangle,\qquad q^2\le (|m|+|X|^2)R_W .
\end{equation}
Here $q$ is the inner product of $(\sqrt{|m|},-X)$ and $\big(\frac{\Psi^{-2/m}|W|^2}{\sqrt{|m|}},W\big)$ in $\mathbb R\oplus TM$. Under \eqref{oscexact}, $\omega(|m|+\|X\|_\infty^2)\le1$, so
\[\int\Psi R_W\le\omega\int\Psi q^2\le\omega\int\Psi(|m|+|X|^2)R_W\le\int\Psi R_W .\]
If $W\not\equiv0$, then $\omega>0$ and equality holds in Cauchy--Schwarz wherever $W\ne0$. On $\{W\ne0\}$, both first components are positive, so $q>0$ there and $q=0$ elsewhere. This contradicts $\int\Psi q=\frac m2\int\Div(\Psi W)=0$.

For a general pair satisfying \eqref{oscquant}, we have $B^{-1}\le\Psi\le B$ since $\int\Psi=1$. Write
\[e=\|E\|_2+\|\defK\|_2,\qquad N=\|W\|_{H^1}+\|W\|_4^2 .\]
The error integrals in \eqref{weightcomp} and \eqref{d2} are bounded by $CeN$, indeed, $\Div W=-\big(1-\frac2m\big)q$ implies $\|q\|_2\le C\|\nabla W\|_2$. Thus
\begin{equation}\label{wb}
 \int\Psi\left(\tfrac12|dW^\flat|^2+R_W\right)\le \omega\int\Psi q^2+C e N .
\end{equation}
The density $\Psi$ remains the one associated with $X$. Only the term $\langle X,W\rangle$ uses the truncation $Y$ from Corollary~\ref{cut}, at level
\[L=|m|(K-1)_++\frac{\delta_0}{4}|m|\max\{K,1\} .\]
Since $Y=\theta(|X|^2)X$ with $0\le\theta\le1$,
\[\|X-Y\|_4^2\le\|X^{\otimes2}-Y^{\otimes2}\|_2\le C e.\]
Write $q=\big(\Psi^{-2/m}|W|^2-\langle Y,W\rangle\big)+\langle Y-X,W\rangle$. By the Cauchy--Schwarz inequality as in \eqref{qpoint} and H\"older's inequality, we obtain
\[\begin{aligned}
 \big(\Psi^{-2/m}|W|^2-\langle Y,W\rangle\big)^2&\le(|m|+L)R_W,\\
 \int\Psi\langle Y-X,W\rangle^2&\le B\|Y-X\|_4^2\|W\|_4^2\le CeN.
 \end{aligned}\]
Applying Young's inequality with parameter $\frac{\delta_0}{4}$ gives
\begin{equation}\label{qcut}
 \int\Psi q^2\le\left(1+\frac{\delta_0}4\right)(|m|+L)\int\Psi R_W+C e N .
\end{equation}
Since $|m|+L=|m|\max\{K,1\}(1+\frac{\delta_0}4)$, \eqref{oscquant} implies
\[\omega\left(1+\frac{\delta_0}4\right)(|m|+L)\le(1-\delta_0)\left(1+\frac{\delta_0}4\right)^2\le1-\frac{\delta_0}2 .\]
Combining \eqref{qcut} with \eqref{wb} leaves at least $\frac{\delta_0}2\int\Psi R_W$ on the left. With $\int\Psi R_W$ controlled, \eqref{qcut} also bounds $\|q\|_2^2$, so
\[\|dW^\flat\|_2^2+\|W\|_2^2+\|W\|_4^4+\|q\|_2^2\le C e N .\]
From \eqref{Hcoef} and \eqref{d1}, we have $\|A_W\|_2^2\le CeN+C\|q\|_2^2$. Since $|\nabla W|^2=|A_W|^2+\frac12|dW^\flat|^2$, we get $N^2\le CeN$. Solving \eqref{WE} for $E_m(-\nabla f)$ yields
\begin{equation}\label{gradtransfer}
 \|W\|_{H^1}+\|W\|_4^2+\|E_m(-\nabla f)\|_2\le C e .
\end{equation}
All constants here depend only on $n,I,B,K,\delta_0$.

\begin{lemma}\label{grad}
For any smooth $\Psi>0$ with $\int\Psi=1$, $B_\Psi\le B$ and $f=\log\Psi$, we have
\[\|\nabla f\|_{H^1}+\|\nabla f\|_4^2\le C(n,I,B,K)\big(\|E_m(-\nabla f)\|_2+\|\defK\|_2\big)\]
for $m\in I$ and $K\ge0$. If $E_m(-\nabla f)=0$, then $\nabla f=0$.
\end{lemma}

\begin{proof}
For $X=-\nabla f$, the vorticity vanishes and $F=-1-\frac U{|m|}$ with $U=\Psi^{-1}\Delta\Psi=\Delta f+|\nabla f|^2$. The choice $V=\nobreak\Psi^{1+2/m}\nabla f$ in \eqref{firstorder} produces the same $U$ in the coefficient of $F$,
\[-2\langle\nabla f,V\rangle-|m|\Div V =-|m|\Psi^{1+2/m}\big(\Delta f+|\nabla f|^2\big)=-|m|\Psi^{1+2/m}U .\]
Integration by parts gives $|m|\int\Psi^{2/m}\Delta\Psi=2\int\Psi^{1+2/m}|\nabla f|^2$ for the linear term in $U$. Thus
\begin{equation}\label{gradtest}
 \int\Psi^{1+2/m}\left(U^2+2|\nabla f|^2\right)=-\mathcal E_{-\nabla f}(\Psi^{1+2/m}\nabla f).
\end{equation}
For $E_m(-\nabla f)=0$, the left side vanishes and $\nabla f=0$. In general, \eqref{error} and $B^{-1}\le\Psi\le B$ give
\[\|U\|_2^2+\|\nabla f\|_2^2\le C\|E_m(-\nabla f)\|_2\big(\|\nabla^2 f\|_2+\|\nabla f\|_4^2\big).\]

Both norms on the right can be estimated in terms of $J=\|\nabla^2\Psi\|_2$. Integrating $\Div(|\nabla\Psi|^2\nabla\Psi)$ against $\Psi$ yields
\[\|\nabla\Psi\|_4^4\le \|\Psi\|_\infty\|\nabla\Psi\|_4^2\big(2J+\|\Delta\Psi\|_2\big).\]
Since $|\Delta\Psi|\le\sqrt n|\nabla^2\Psi|$, we have $\|\nabla\Psi\|_4^2\le CJ$. The identity $\nabla^2 f=\Psi^{-1}\nabla^2\Psi-df\otimes df$ gives $\|\nabla^2 f\|_2+\|\nabla f\|_4^2\le CJ$. In the integrated Bochner formula, the lower bound $\Ric_g\ge-(K+\defK)g$ implies
\begin{align*}
J^2&\le\|\Delta\Psi\|_2^2+K\|\nabla\Psi\|_2^2+\|\defK\|_2\|\nabla\Psi\|_4^2\le C\big(\|U\|_2^2+\|\nabla f\|_2^2\big)+C\|\defK\|_2J.
\end{align*}
Estimating the first two norms by \eqref{gradtest} and the bound just proved, we find
\[J^2\le C\big(\|E_m(-\nabla f)\|_2+\|\defK\|_2\big)J.\]
For $J>0$ divide by $J$. The bound for $\|\nabla f\|_2$ follows from $\|\nabla f\|_2^2\le C\|E_m(-\nabla f)\|_2J$, which also covers $J=0$.
\end{proof}

\begin{proof}[Completion of the proof of Theorem~\ref{oscThm}]
If $E=0$, then $W=0$ by \eqref{wexact}--\eqref{qpoint} and the equality argument above. Substitution in \eqref{WE} gives $E_m(-\nabla f)=0$, and hence $X=-\nabla f=0$ by \eqref{gradtest}. Applying Lemma~\ref{grad} to \eqref{gradtransfer} yields \eqref{oscbound}. In the derivative
\[\nabla X^\flat=\Psi^{-2/m}\nabla W^\flat-\frac2m\Psi^{-2/m}df\otimes W^\flat-\nabla^2f\]
the mixed term has $L^2$ norm at most $C\|\nabla f\|_4\|W\|_4\le Ce$. Using \eqref{divW} for the undifferentiated terms gives $\|X\|_{H^1}+\|X\|_4^2\le Ce$. The bounds for $\Ric_g+g$ and $\Omega_X$ follow from \eqref{res} and $|\Omega_X|\le\sqrt2|\nabla X|$.
\end{proof}

\section{Rigidity from the fourth and tenth moments}\label{strong}

When $E_m(X)=0$, dropping $\|\Omega_X\|_2^2$ and the square involving $\Div X$ in \eqref{square} leaves
\[2\|X\|_2^2\le\left(\frac12+\frac1m\right)^2\|X\|_4^4.\]
Using $\|X\|_4^4\le\|X\|_\infty^2\|X\|_2^2$ here leads to the coefficient in \cite[Corollary~27]{CC}. We retain the difference $L\int|X|^2-\int|X|^4$ and use it to estimate $\int |X|^2\Div X$ in \eqref{energyid}.

Allow $\lambda$ to vary and $E_{m,\lambda}$ to be nonzero. For $u=|X|^2$ and $L>0$, the condition $\mathcal M(X)\le L$ means $\int u^5\le L^3\int u^2$. By H\"older's inequality, we get
\begin{equation}\label{momentineq}
 \int u^2\le\left(\int u\right)^{3/4}\left(\int u^5\right)^{1/4} \le\left(L\int u\right)^{3/4}\left(\int u^2\right)^{1/4}.
\end{equation}
In particular $\int u(L-u)\ge0$. For $u>0$, the logarithmic multiplier satisfies
\[ \frac{d}{du}\left[u\left(1+\log\frac Lu\right)\right]=\log\frac Lu .\]
With $t=\log\frac Lu$, the two exponential combinations entering the moment bounds take the form
\[u^2(e^t-1)=u(L-u),\qquad u^2(e^{-3t}-1)=\frac{u^5}{L^3}-u^2 .\]
After integration, $L\int u-\int u^2\ge0$ by \eqref{momentineq} and $L^{-3}\int u^5-\int u^2\le0$ by hypothesis.

\begin{lemma}\label{loglemma}
There is a numerical constant $\theta\in\big(0,\frac23\big)$ such that for $\frac12\le p\le1$ and $t\in\mathbb R$,
\begin{equation}\label{logineq}
 \left(1+\frac{(3p-2)^2}{4\theta}\right)t^2-pt \le \theta(e^t-1)+\frac{\theta+p}{3}(e^{-3t}-1).
\end{equation}
\end{lemma}

\begin{proof}
For fixed $t$, the right side minus the left side of \eqref{logineq} is concave in $p$, with second derivative $-\frac{9t^2}{2\theta}$. At $p=\frac12,1$ and $\theta=\frac23$, the respective coefficients of $t^2$ on the left are bounded above by $A=\frac98,\frac{11}8$. After cancellation of the linear terms, it suffices to show
\[\theta(e^t-1-t)+\frac{\theta+p}{3}(e^{-3t}-1+3t)>At^2 \qquad(t\ne0).\]
For $t<0$, we have $e^{-3t}-1+3t\ge\frac92t^2$ and $\frac32(\theta+p)>A$. For $0<t\le\frac12$,
\[\frac{e^{-3t}-1+3t}{t^2}=9\int_0^1(1-v)e^{-3tv}\,dv\ge4\left(e^{-3/2}+\frac12\right)>\frac52 .\]
Since $e^t-1-t\ge\frac12t^2$, the total coefficient is at least $\frac{\theta}{2}+\frac{5(\theta+p)}6>A$.

For $t\ge\frac12$, we use $e^{-3t}>0$ and $e^t\ge\sum_{j=0}^{5}\frac{t^j}{j!}$. For $p=\frac12$ and $p=1$ respectively, the resulting lower bounds for $360$ times the right side minus the left side are
\begin{align*}
 P_1(t)&=2t^5+10t^4+40t^3-285t^2+420t-140,\\
 P_2(t)&=2t^5+10t^4+40t^3-375t^2+600t-200 .
\end{align*}
On $\big[\frac12,1\big]$, we have $P_i''(t)\le P_i''(1)<0$ for $i=1,2$. The endpoint values are
\[\big(P_1(\tfrac12),P_1(1)\big)=\left(\tfrac{71}{16},47\right),
 \qquad
 \big(P_2(\tfrac12),P_2(1)\big)=\left(\tfrac{191}{16},77\right).\]
For $t\ge1$, write
\begin{align*}
 P_1(t)&=\left(t-\frac32\right)^2\left(2t^3+16t^2+\frac{167t-141}2\right)+\frac{165t+149}8,\\ 
 P_2(t)&=(t-2)^2(2t^3+18t^2+104t-31)+60t-76.
\end{align*}
All factors in the expression for $P_1$ are nonnegative and $165t+149>0$. In $P_2$, the cubic factor is at least $93$, so $P_2(t)\ge\frac49\cdot93-16>0$ for $1\le t\le\frac43$. For $t\ge\frac43$, we have $60t-76>0$.

For each endpoint in $p$, divide the right side minus the left side of \eqref{logineq} by $t^2$ and extend the quotient continuously to $t=0$. At $\theta=\frac23$, its value there is
\[\frac{\theta}{2}+\frac{3(\theta+p)}2-1-\frac{(3p-2)^2}{4\theta}>0 .\]
As $|t|\to\infty$, this quotient tends to $+\infty$ uniformly for $\frac12\le\theta\le\frac23$. On the remaining compact interval of $t$, we can choose a common $\theta$ slightly below $\frac23$ for both endpoints by continuity.
\end{proof}

Denote the coefficients in \eqref{square} and \eqref{energyid} and their ratio by
\[\sigma=\frac12-\frac1m,\qquad \gamma=\frac12-\frac2m,\qquad p=\frac{\sigma}{\gamma}.\]
Here $\frac12<p<1$ and $(3p-2)\gamma=1-\sigma$. We keep $3p-2$ as a factor throughout, since $1-\sigma=\frac12+\frac1m$ vanishes at $m=-2$.

\begin{lemma}\label{mul}
If $\mathcal M(X)\le L$, for some $L>0$, then we have
\begin{equation}\label{mult}
\begin{aligned}
 (3p-2)^2\left(\gamma\int u\Div X-\|\nabla X\|_2^2\right)
 \le{}&\theta\|\Div X-\sigma u\|_2^2+\theta(1-\sigma)^2\int u(L-u).
\end{aligned}
\end{equation}
\end{lemma}

\begin{proof}
On $\{u>0\}$, we put $t=\log\frac Lu$. The field $u(1+t)X$ extends by zero to a $C^1$ field, since $v\mapsto |v|^2\log|v|^2\,v$ and its derivative tend to zero at the origin. Integrating
\[\Div\big(u(1+t)X\big)=u(1+t)\Div X+2t A_X(X,X)\]
with the products involving $t$ extended by zero, we obtain
\[\int u\Div X=-\int tu\Div X-2\int t A_X(X,X).\]
Write $tu\Div X=tu(\Div X-\sigma u)+\sigma tu^2$. For the first summand,
\[(3p-2)^2\gamma |tu|\,|\Div X-\sigma u| \le \theta|\Div X-\sigma u|^2+\frac{(3p-2)^4\gamma^2}{4\theta}t^2u^2.\]
Since $|A_X(X,X)|\le u|\nabla X|$, we have $2\gamma|t A_X(X,X)|\le|\nabla X|^2+\gamma^2t^2u^2$. Collecting the $t^2u^2$ and $tu^2$ terms and using $(3p-2)\gamma=1-\sigma$ bounds the left side of \eqref{mult} by
\[\theta\|\Div X-\sigma u\|_2^2+(1-\sigma)^2\int u^2\left[\left(1+\frac{(3p-2)^2}{4\theta}\right)t^2-pt\right].\]
In the last integral $u^2e^t=Lu$ and $u^2e^{-3t}=\frac{u^5}{L^3}$. Lemma~\ref{loglemma} on $\{u>0\}$ bounds the integral multiplying $(1-\sigma)^2$ by
\[\theta\int u(L-u)+\frac{\theta+p}{3}\left(L^{-3}\int u^5-\int u^2\right).\]
The contribution from $e^{-3t}-1$ is nonpositive since $\int u^5\le L^3\int u^2$.
\end{proof}

Let $\lambda_*=-\max_M\lambda>0$. Multiply \eqref{energyid} by $(3p-2)^2$ and apply \eqref{mult} to the difference $\gamma\int u\Div X-\|\nabla X\|_2^2$. On moving $-\theta(1-\sigma)^2\int u^2$ to the left, we obtain the coefficient $(1-\sigma)^2\left(\theta+\frac1{|m|\gamma^2}\right)$. To cancel $\int u^2$, add $\big(\theta+\frac1{|m|\gamma^2}\big)$ times \eqref{square}. The coefficient of $-\int\lambda u$ becomes
\[(3p-2)^2+2\left(\theta+\frac1{|m|\gamma^2}\right)=2\theta+\frac{(1-\sigma)^2+\frac2{|m|}}{\gamma^2}=2\theta+p^2 .\]
Using $-\int\lambda u\ge\lambda_*\int u$ gives
\begin{equation}\label{finalpin}
\begin{aligned}
 &\big[(2\theta+p^2)\lambda_*-\theta(1-\sigma)^2 L\big]\|X\|_2^2+\frac{\|\Div X-\sigma u\|_2^2}{|m|\gamma^2}
        +\left(\theta+\frac1{|m|\gamma^2}\right)\|\Omega_X\|_2^2\\
 &\le\left((3p-2)^2+\theta+\frac1{|m|\gamma^2}\right)\left((n-2)\int X(\lambda)+\mathcal E_X(X)\right)-(3p-2)^2\int E_{m,\lambda}(X,X).
\end{aligned}
\end{equation}
At $m=-2$, we have $\sigma=1$ and $3p-2=0$, so \eqref{square} alone suffices.

\begin{proof}[Proof of Theorem~\ref{pinch}]
For $m\ne-2$, the strict inequality $\theta<\frac23$ in Lemma~\ref{loglemma} gives
\begin{equation}\label{strictL}
 \frac{2\theta+p^2}{\theta(1-\sigma)^2}=\frac{2+\theta^{-1}p^2}{(1-\sigma)^2}>\frac{2+\tfrac32p^2}{(1-\sigma)^2}=L(m).
\end{equation}
In \textup{(i)}, suppose $X\not\equiv0$ and take $L=\mathcal M(X)$. For $m\ne-2$, \eqref{pbound} and \eqref{strictL} imply
\[(2\theta+p^2)\lambda_*-\theta(1-\sigma)^2 L>0\]
even when $L=\lambda_*L(m)$. At $m=-2$, the coefficient of $\|X\|_2^2$ in \eqref{finalpin} is $(2\theta+\frac49)\lambda_*>0$. Since $E_{m,\lambda}=0$ and $\int X(\lambda)\le0$, the right side of \eqref{finalpin} is nonpositive, contradicting $\|X\|_2>0$.

For \textup{(ii)}, we need strict positivity for some $L>|m|(K-1)_+$, that is
\[2\theta+p^2-\theta(1-\sigma)^2L>0 .\]
Such an $L$ exists by \eqref{Kcond} and \eqref{strictL} when $m\ne-2$. At $m=-2$, any finite $L>2(K-1)_+$ suffices. For $\|X\|_\infty^2\le L$, we have $\mathcal M(X)\le L$ and $\|X\|_4^2\le\sqrt L\|X\|_2$. Since $X(\lambda)=0$, \eqref{error} and \eqref{bdenergy} bound the right side of \eqref{finalpin} by
\[C\|E_m(X)\|_2\big(\|\nabla X\|_2+\|X\|_4^2\big) \le C\|E_m(X)\|_2\big(\|X\|_2+\|E_m(X)\|_2\big).\]
Solving this quadratic inequality for $\|X\|_2$ yields $\|X\|_2\le C\|E_m(X)\|_2$, and hence $\Size(X)\le C\|E_m(X)\|_2$ by \eqref{bdenergy}. For general $X$, apply the same estimate to the field $Y$ truncated at level $L$ as in Corollary~\ref{cut}. Through \eqref{transfer}--\eqref{transfer2}, we get
\[\Size(X)\le C\|E_m(Y)\|_2+C\big(\|E_m(X)\|_2+\|\defK\|_2\big) \le C\big(\|E_m(X)\|_2+\|\defK\|_2\big).\]
Both strict inequalities for $L$ remain valid in a neighborhood of $(m,K)$, including at $m=-2$. A finite subcover of any compact parameter set in \eqref{Kcond} gives the uniform constant in \eqref{Kbound}.
\end{proof}

\begin{corollary}\label{variable}
Let $m<0$, $\lambda_*=-\max_M\lambda>0$ and $0<L\le\lambda_*L(m)$. If $\mathcal M(X)\le L$, then one has
\begin{align*}
 \|X\|_{H^1}+\|X\|_4^2+\|\Ric_g-\lambda g\|_2+\|\Omega_X\|_2 \le C\left(\|E_{m,\lambda}\|_2+\sqrt{(n-2)\left(\int X(\lambda)\right)_+}\right)
\end{align*}
with $C=C(n,m,\lambda_*,L)$.
\end{corollary}
\begin{proof}
Set $e=\|E_{m,\lambda}\|_2+\sqrt{(n-2)(\int X(\lambda))_+}$. By \eqref{momentineq}, we have
\[\|X\|_4^2\le\sqrt L\|X\|_2,\qquad \left|\int u\Div X\right|\le\sqrt{nL}\|X\|_2\|\nabla X\|_2.\]
Substituting into \eqref{energyid} and using \eqref{error} gives $\|\nabla X\|_2\le C(\|X\|_2+e)$. In \eqref{finalpin}, this leaves $\|X\|_2^2\le Ce(\|X\|_2+e)$, and hence $\|X\|_2\le Ce$. The curvature term follows from $\Ric_g-\lambda g=E_{m,\lambda}-A_X+\frac1m X^{\otimes2}$.
\end{proof}

\section{Estimates without vorticity observations}\label{special}

For $m\le2-n$, the factor $(n-2+m)_+$ in \eqref{osc} vanishes. Choose $Y$ as in Corollary~\ref{cut} with $L=1+(K-1)_+\max_{m\in I}|m|$. Under \eqref{geometry}, $\defK=0$, and it follows from Corollary~\ref{cut} that $\|E_m(Y)\|_2\le C\|E_m(X)\|_2$. The stationary density $\Psi_Y$ in \eqref{psi} with $X=Y$ satisfies $B_{\Psi_Y}\le C$ by Lemma~\ref{density}, while $\mathcal A_m(\Psi_Y)=0$. Theorem~\ref{oscThm} with $\delta_0=1$, together with \eqref{transfer2}, gives the estimate in Theorem~\ref{free},
\[\Size(X)\le\Size(Y)+C\|E_m(X)\|_2\le C\|E_m(X)\|_2 .\]
This covers every $m<0$ for $n=2$ and every $m\le-1$ for $n=3$.

\subsection{An adjoint eigenfunction for \texorpdfstring{$m\le-2$}{m at most -2}}

Suppose $m\le-2$, so $s=1+\frac2m\in[0,1)$. Following \cite[Sections~5--6]{CC}, the twisted exterior derivative and its formal adjoint acting on a form $\alpha$ are
\[d_v\alpha=d\alpha+vY^\flat\wedge\alpha,\qquad \delta_v\alpha=\delta\alpha+v\iota_Y\alpha ,\]
here $v\in\mathbb R$. Since $\langle\Omega_Y,Y^\flat\wedge V^\flat\rangle=\Omega_Y(Y,V)$, the two terms on the left of \eqref{firstorder} combine. With $F=-1+\frac{\Div Y-|Y|^2}{|m|}$, we get
\begin{equation}\label{twisted}
 \int\langle\Omega_Y,d_s V^\flat\rangle =|m|\int F\delta_{1-s} V^\flat+\mathcal E_Y(V) .
\end{equation}
When $E_m(Y)=0$, this is the weak form of \cite[Eq.~(36)]{CC}. For the test in \eqref{twisted}, we take the positive principal eigenfunction of $(\delta_s d_{1-s})^*=\delta_{1-s}d_s$ from \cite[Eqs.~(43)--(44)]{CC}, normalized by
\begin{equation}\label{eigen}
 \delta_{1-s}d_s\varphi=\mu_1\varphi,\qquad \int\varphi=1 .
\end{equation}
Existence and uniqueness up to scale follow from \cite[Lemma~4.1]{AMS}.

\begin{lemma}\label{phiest}
Suppose \eqref{geometry} holds, $m\in I$, $m\le-2$ and $\|Y\|_\infty\le M_0$. Then one has
\begin{equation}\label{phih}
 0\le\mu_1\le\tfrac14\|Y\|_2^2,\qquad c\le\varphi\le C,\qquad \|d_s\varphi\|_{H^1}\le C\|Y\|_{H^1},
\end{equation}
the constants depend only on $n,I,K,D,M_0$.
\end{lemma}

\begin{proof}
When $s>0$, testing \eqref{eigen} with $\varphi^{(1-s)/s}$ yields
\[\mu_1\int\varphi^{1+(1-s)/s} =\frac{1-s}{s}\int\varphi^{(1-s)/s-1}|d_s\varphi|^2\ge0\]
as in \cite[Lemma~33]{CC}. At $s=0$, the normalized eigenfunction is $\varphi=1$ with $\mu_1=0$. Expanding \eqref{eigen} gives
\begin{equation}\label{phieq}
 -\Delta\varphi-s\Div(\varphi Y)+(1-s)Y(\varphi)+s(1-s)|Y|^2\varphi=\mu_1\varphi.
\end{equation}
Dividing by $\varphi$ and completing the square, $v=\log\varphi$ satisfies
\begin{equation}\label{philog}
 \Delta v=-s\Div Y+\tfrac14 |Y|^2-\mu_1 -\left|\nabla v-\tfrac{1-2s}{2}Y\right|^2 .
\end{equation}
Integrating this identity gives
\[\mu_1+\left\|\nabla v-\frac{1-2s}{2}Y\right\|_2^2 =\tfrac14\|Y\|_2^2 .\]
Since $\mu_1\ge0$ and $|1-2s|\le1$, we have $\|dv\|_2\le\|Y\|_2$.

To bound $\varphi$ from above, test \eqref{phieq} against $\varphi^{p-1}$, $p\ge2$. Integrating $\Div(\varphi Y)$ by parts and dropping $s(1-s)\int|Y|^2\varphi^p\ge0$ yields
\[(p-1)\int\varphi^{p-2}|d\varphi|^2 \le \mu_1\int\varphi^p+(s(p-1)+1-s)M_0\int\varphi^{p-1}|d\varphi|.\]
By Young's inequality, $\|d(\varphi^{p/2})\|_2^2\le Cp^2\int\varphi^p$. Applying \eqref{sobolev} to $\varphi^{p/2}$ gives
\[\|\varphi\|_{np/(n-1)}\le(Cp^2)^{1/p}\|\varphi\|_p .\]
In Moser's iteration \cite{Moser}, \cite[Chap.~2]{SCbook}, we choose $p_j=2\big(\frac n{n-1}\big)^j$. As $\int\varphi=1$,
\[\|\varphi\|_\infty\le\prod_{j=0}^\infty(Cp_j^2)^{1/p_j}\|\varphi\|_2 \le C\|\varphi\|_\infty^{1/2}, \qquad\sum_{j=0}^\infty\frac{\log(Cp_j^2)}{p_j}<\infty .\]

On $U_0=\{\varphi\ge\frac12\}$, we have $v\ge-\log2$, and $1=\int\varphi\le\frac12+\|\varphi\|_\infty\mu(U_0)$ implies $\mu(U_0)\ge c>0$. For $\bar v=\int v\le\log\int\varphi=0$, averaging $-v+(v-\bar v)$ over $U_0$ gives
\[-\bar v\le\log2+\mu(U_0)^{-1/2}\|v-\bar v\|_2\le\log2+C\|dv\|_2.\]
Thus $\|v\|_2\le C$ through \eqref{sobolev}. For the pointwise lower bound, integrate $\partial_tP_tv=P_t\Delta v$ with $\Delta v\le-s\Div Y+\frac14 M_0^2$ from \eqref{philog}, using \eqref{divheat}, we obtain
\[P_1v-v\le \int_0^1\left(s\|P_t\Div Y\|_\infty+\frac{M_0^2}4\right)\,dt\le C\]
Since $\|P_1v\|_\infty\le C\|v\|_2$ by \eqref{hk}, we get $v\ge-C$ and $\varphi\ge e^{-C}$.

The upper bound on $\varphi$ and $d\varphi=\varphi\,dv$ imply $\|d\varphi\|_2\le C\|Y\|_2$. Expanding $\Div(\varphi Y)$ in \eqref{phieq} and using $\mu_1\le\frac14 M_0\|Y\|_2$, we have $\|\Delta\varphi\|_2\le C\|Y\|_{H^1}$. The estimate for $\nabla d_s\varphi$ in \eqref{phih} follows from \eqref{boch} and the product rule
\[\nabla d_s\varphi=\nabla^2\varphi+s\,d\varphi\otimes Y^\flat+s\varphi\nabla Y^\flat .\]
\end{proof}

For $V^\flat=d_s\varphi$, we have $d_sV^\flat=s\varphi\,dY^\flat$ and $\delta_{1-s}V^\flat=\mu_1\varphi$ by \eqref{eigen}. Substituting into \eqref{twisted} gives
\[s\int\varphi|\Omega_Y|^2=|m|\mu_1\int F\varphi+\mathcal E_Y(V).\]
Integrating \eqref{phieq} yields $\mu_1=(1-s)\int\varphi(s|Y|^2-\Div Y)$. Eliminating $\int\varphi\Div Y$ from $\int F\varphi$ with $1-s=\frac2{|m|}$ gives
\[\int F\varphi=-1-\frac{\mu_1}{2}-\frac2{m^2}\int\varphi|Y|^2 .\]
Combining the two identities, we get
\begin{equation}\label{signid}
 s\int\varphi|\Omega_Y|^2+|m|\mu_1\left(1+\frac{\mu_1}{2}+\frac2{m^2}\int\varphi|Y|^2\right)=\mathcal E_Y(V).
\end{equation}
The term involving $|m|\mu_1$ is nonnegative. By \eqref{error} and Lemma~\ref{phiest}, $|\mathcal E_Y(V)|\le C\|E_m(Y)\|_2\|Y\|_{H^1}$. Since $\varphi\ge c>0$,
\[s\|\Omega_Y\|_2^2\le C\|E_m(Y)\|_2\|Y\|_{H^1}.\]
The factor $s$ in \eqref{signid} suffices for \eqref{coerc}, since $s^2\le s$ and $\|\Omega_Y\|_{p_*}\le\|\Omega_Y\|_2$. Squaring \eqref{coerc} gives
\begin{align*}
 \|Y\|_{H^1}^2&\le C\|E_m(Y)\|_2^2+C s^2\|\Omega_Y\|_2^2 \le C\|E_m(Y)\|_2^2+C\|E_m(Y)\|_2\|Y\|_{H^1}.
\end{align*}
Absorbing $\frac12\|Y\|_{H^1}^2$ leaves $\|Y\|_{H^1}\le C\|E_m(Y)\|_2$ uniformly up to $s=0$. Applying \eqref{bdenergy} and Corollary~\ref{cut} then yields \eqref{unobs} for $m\in I$, $m\le-2$.

\subsection{Explicit intervals and diameter growth}\label{width}

\begin{proof}[Completion of the proof of Theorem~\ref{free}]
If $0\le K\le1$, then $|m|(K-1)_+=0$, so Theorem~\ref{pinch}\textup{(ii)} applies for every $m<0$. Suppose $n=3$, $K>1$ and $-1\le m\le-\frac12$. Since $|m|(K-1)_+<K$, we may truncate at $L=K$ in Corollary~\ref{cut}. Applying Proposition~\ref{ratio} with $M_0=\sqrt K$ and $t=\frac1{2K}$, it follows from \eqref{rhobound} that
\begin{equation} \label{cnst}
 \log B_{\Psi_Y} \le\left(\frac23+\sqrt{\frac49+\frac{24}5}\right)D\sqrt K+2\sqrt{\frac4{27}+\frac{24}5} \le 3D\sqrt K+\frac92=:H .
\end{equation}
For $-1\le m\le-1+e^{-2H}$, we have $|m|>\frac12$ and
\[(1+m)\exp\left(\frac{2H}{|m|}\right)\le\exp\left(\frac{2H}{e^{2H}-1}\right)\le\frac32 .\]
Here $\frac{2H}{e^{2H}-1}\le\frac1{1+H}\le\frac2{11}$ because $H\ge\frac92$. Using $2-m\le3$ in \eqref{osc}, we get
\[\mathcal A_m(\Psi_Y)\le (2-m)(1+m)\big(e^{2H/|m|}-1\big)\le \frac92<6.\]
Thus $\Psi_Y$ satisfies \eqref{oscquant} with $\delta_0=1$. Applying Theorem~\ref{oscThm} to $Y$ and \eqref{transfer2} to $X$ proves \eqref{unobs} in dimension three.

Let $n\ge4$. For $-2<m\le-2+\min\big\{1,\frac{2}{\sqrt{1+K}}\big\}$, we have $|m|\ge1$ and
\[(K-1)_+(2+m)^2\le4<8|m| .\]
Multiplying by $\frac{|m|}{(2+m)^2}$ gives $|m|(K-1)_+<\frac{8m^2}{(2+m)^2}<L(m)$. The estimate in Theorem~\ref{pinch}\textup{(ii)} is uniform on the closure of this interval in $I$, including $m=-2$ if $-2\in I$.
\end{proof}

In dimension three, any nontrivial solution with $E_m(X)=0$, $\Ric_g\ge-Kg$ and $-1<m\le-\frac12$ must have $K>1$. Taking $D=\diam_g M$ in \eqref{cnst} yields $1+m>e^{-2H}$, or equivalently
\begin{equation}\label{rate}
 \sqrt K\,\diam M>\frac{-\log(1+m)-9}{6}.
\end{equation}
In particular, if $m_j\to-1$ from above and $K$ is fixed, then $\diam_{g_j}M_j\to\infty$.

\subsection{Rescaling and the order of the estimate}

For constant $\lambda=-\tau<0$, put $\widehat g=\tau g$ and $\widehat X=\tau^{-1}X$. The connection, the covariant Ricci tensor and the normalized measure are unchanged. With the metric explicitly, the residual becomes
\[\widehat X^{\flat_{\widehat g}}=X^{\flat_g},\qquad
 E_m(\widehat g,\widehat X)=E_{m,-\tau}(g,X),\qquad
 \widehat H_2=\tau^{-1}H_2 .\]
For covariant two-tensors $T$, $\|T\|_{L^p(\widehat g)}=\tau^{-1}\|T\|_{L^p(g)}$. In the rescaled metric, the parameters in \eqref{geometry} are $\frac K\tau,\sqrt\tau D$ and $\widehat\Pi_\Lambda=\Pi_{\tau\Lambda}$. Multiplying \eqref{main} for $(\widehat g,\widehat X)$ by $\tau$ gives
\begin{align*}
 &\big(\tau\|X\|_2^2+\|\nabla X\|_2^2\big)^{1/2}
   +\|X\|_4^2+\|\Ric_g+\tau g\|_2+\|\Omega_X\|_2\\
 &\qquad\le C\left(\|E_{m,-\tau}\|_2+\left|1+\frac2m\right|\|\Pi_{\tau\Lambda_0}\Omega_X\|_2\right).
\end{align*}
The density in \eqref{psi} is unchanged since $\widehat\Delta=\tau^{-1}\Delta$ and $\widehat X=\tau^{-1}X$. We have $\mathcal M_{\widehat g}(\widehat X)=\tau^{-1}\mathcal M_g(X)$, and \eqref{Kcond} takes the form $|m|(K-\tau)_+\le\tau L(m)$.

On a closed connected manifold with $\Ric_g=-g$, let $f$ be a nonconstant smooth function. Then $X_t=t\nabla f$ has $\Omega_{X_t}=0$ and, for $t>0$,
\[E_m(X_t)=t\nabla^2 f+\frac{t^2}{|m|}df\otimes df,\qquad
 \lim_{t\to0^+}\frac{\|X_t\|_{H^1}}{\|E_m(X_t)\|_2}=\frac{\|\nabla f\|_{H^1}}{\|\nabla^2 f\|_2}>0 ,\]
here $\nabla^2f\not\equiv0$, since otherwise $\Delta f=0$ and $f$ would be constant. At $\lambda=0$, let $V$ be a parallel unit field on a flat torus. For $X_t=tV$, we have
\[\Omega_{X_t}=0,\qquad
 \|X_t\|_{H^1}=t,\qquad
 \|E_{m,0}(X_t)\|_2=\frac{t^2}{|m|}.\]
Thus $\|X_t\|_{H^1}\le C\|E_{m,0}(X_t)\|_2$ fails as $t\to0^+$ even on this fixed torus. For exact solutions, the comparison of weights still gives rigidity at $\lambda=0$.

\begin{corollary}\label{steady}
Let $m<0$ and $\lambda\le0$ be constant. If \eqref{qee} holds and $\mathcal A_m(\Psi)\le2n$, then $X=0$.
\end{corollary}
\begin{proof}
For $\lambda<0$, rescaling reduces the claim to Theorem~\ref{oscThm}. At $\lambda=0$, the proof of Proposition~\ref{two} gives \eqref{d1} with $E=E_{m,0}$ and \eqref{d2} without $\int\Psi|W|^2$. By \eqref{weightcomp}, we obtain
\[\int\Psi\left(\frac12|dW^\flat|^2+\frac{\Psi^{-4/m}}{|m|}|W|^4+\frac{2n-\mathcal A_m(\Psi)}{nm^2}q^2\right)\le0 .\]
Since $\int\Psi^{1-4/m}|W|^4=0$, we have $X=-\nabla\log\Psi=0$ by \cite[Lemma~35]{CC}.
\end{proof}

Let $n\ge3$ and $-\min\{n-2,2\}<m<0$. Every nontrivial solution with $\lambda=-1$ must satisfy
\[B_\Psi>\left(1+\frac{2n}{(2-m)(n-2+m)}\right)^{|m|/2}, \qquad \mathcal M(X)>L(m)\]
by Theorems~\ref{oscThm} and~\ref{pinch}. As in Section~\ref{trunc}, evaluating \eqref{qee} at a maximum of $|X|^2$ yields
\[\max_M\big(-\lambda_{\min}(\Ric_g)\big)>1+\frac{L(m)}{|m|} .\]
For $n\ge4$, the right side is of order $(2+m)^{-2}$ as $m\to-2$ from above.

In dimension three, the lower bound tends to $1+L(-1)=\frac{279}{25}$ as $m\to-1$ from above. For $K<\frac{279}{25}$, the bound $\Ric_g\ge-Kg$ therefore excludes nontrivial solutions on some interval $-1<m<-1+\eta(K)$ independently of the diameter.

In dimension three, the problem is to find such an interval for every fixed $K$, without a diameter bound. Retaining the weight in \eqref{weightcomp} avoids the maximum estimate \eqref{cnst}. For $E_m(X)=0$ and $-1<m<0$, \eqref{Hcoef} and \eqref{d1} yield
\[\int\Psi Q\le \frac{(2-m)(1+m)}{3m^2}\int\Psi\left[\left(\frac{\Psi}{\Psi_-}\right)^{-2/m}-1\right]q^2 ,\]
where $\Psi_-=\min_M\Psi$ and $q=W(\log\Psi)$. If the right side is at most $\frac2{m^2}\int\Psi q^2$, then $W=0$ by \eqref{d2} and $X=0$ by \eqref{gradtest}. Since $(2-m)(1+m)\to0$, it suffices to prove
\[\int\Psi\left[\left(\frac{\Psi}{\Psi_-}\right)^{-2/m}-1\right]q^2 \le C(K)\int\Psi q^2\]
uniformly as $m\to-1$ from above.

\section*{Statements and Declarations}
\subsection*{Use of generative artificial intelligence}
During the research for this paper, the author has used ChatGPT as auxiliary research tools from July 2026 to December 2026. Specifically, these tools were used to assist the author in searching for and tracking literature leads and publicly available preprints related to the research direction. They were also used for iterative discussions of the research progress and the author's approaches concerning the problem addressed in this paper. The author also used these tools to assist with Chinese-English translation, formatting adjustments, and language polishing on the basis of the author’s drafts and polishing requirements. Nevertheless, the author takes responsibility for the entire content of this paper.

\end{document}